\documentclass{amsart}

\usepackage[T1]{fontenc}
\usepackage[british]{babel}
\usepackage{mathtools}
\usepackage{amssymb}
\usepackage{amsthm}
\usepackage{tikz}
\usepackage{tikz-cd}
\usepackage[hidelinks,pdfusetitle]{hyperref}
\usepackage{xcolor}

\numberwithin{equation}{section}
\numberwithin{figure}{section}

\theoremstyle{plain}
\newtheorem{thm}{Theorem}[section]
\newtheorem{lem}[thm]{Lemma}
\newtheorem{prop}[thm]{Proposition}
\newtheorem{Cor}[thm]{Corollary}
\newtheorem{criterion}[thm]{Criterion}

\theoremstyle{definition}
\newtheorem{defn}[thm]{Definition}

\theoremstyle{remark}

\newtheorem{remark}[thm]{Remark}

\newcommand{\actson}{\curvearrowright}

\DeclareMathOperator{\Hom}{Hom}
\DeclareMathOperator{\Ann}{Ann}

\newcommand{\Prob}[1]{\operatorname{Prob}\!\left(#1\right)}

\newcommand{\Sub}[1]{\operatorname{Sub}\!\left(#1\right)}
\newcommand{\End}[1]{\operatorname{End}\!\left(#1\right)}

\newcommand{\cO}{\mathcal{O}}

\newcommand{\E}{\mathbb{E}}
\newcommand{\N}{\mathbb{N}}
\newcommand{\Z}{\mathbb{Z}}
\newcommand{\Q}{\mathbb{Q}}
\newcommand{\R}{\mathbb{R}}
\newcommand{\C}{\mathbb{C}}
\newcommand{\bbA}{\mathbb{A}}
\newcommand{\T}{\mathbb{T}}

\newcommand{\F}{\mathbb{F}}

\newcommand{\bbP}{\mathbb{P}}

\newcommand{\bG}{\mathbf{G}}

\newcommand{\GL}[2]{\operatorname{GL}_{#1}\!\left(#2\right)}
\newcommand{\SL}[2]{\operatorname{SL}_{#1}\!\left(#2\right)}

\title{stationary measures on compact abelian groups}
\author{josh frisch and itamar vigdorovich}
\date{}

\begin{document}
\begin{abstract}
A dynamical system $\Gamma\actson X$ is called \emph{stiff} if a
probability measure $\nu$ on $X$ is $\Gamma$-invariant as soon as it is stationary under some non-degenerate
probability measure $\mu$ on $\Gamma$. We give a short and
elementary proof that the action of $\SL{d}{\Z}$ on the torus $\T^d$
is stiff, for all $\mu$, thereby resolving a problem of Furstenberg.

This is a special instance of a general framework we develop, which
yields a `$\mu$-less' equidistribution criterion for stiffness. Our results thus
require no moment or entropy assumptions on $\mu$. They naturally extend to
solenoids in arbitrary characteristic, to nilmanifolds, and to smaller
acting groups. Furthermore, we show that in many cases stiffness for one
$\mu$  implies stiffness for all $\mu$.
Interestingly, this  `one-for-all' phenomenon fails in more general settings,   including  affine actions, 
homogeneous actions $\Gamma\actson G/\Lambda$,  and
 equidistribution of random walks on $\T^d$.
\end{abstract}

\maketitle
\section{Introduction}
We consider  dynamical systems consisting of  a countable  group $\Gamma$ acting by homeomorphisms on  a compact  metrizable space $X$. A probability measure $\nu$ on $X$ is said to be invariant if   $\gamma_*\nu=\nu$ for all $\gamma\in \Gamma$, where $\gamma_*\nu$ denotes the pushforward measure; it is said to be stationary under a probability measure $\mu\in \Prob{\Gamma}$, or in short, $\mu$\emph{-stationary}, if it is `invariant on average':
\[
    \nu=\mu*\nu:=\sum_{\gamma\in \Gamma}\mu(\gamma)\gamma_*\nu.
\]
We will usually assume that the measure $\mu$ is non-degenerate, meaning that its support is not contained in any proper semigroup  of $\Gamma$.

Any invariant measure is of course stationary (for all $\mu$), but the converse is not true in general. Indeed,  while invariant measures do not always exist---as in the case of $\SL{d}{\Z}$ acting on the projective space $\bbP^{d-1}$---$\mu$-stationary measures always exist by the Markov--Kakutani fixed point theorem.

The notion of a stiff dynamical system was introduced by  Furstenberg in \cite{Furs98}.

\begin{defn}[Furstenberg]
    A dynamical system $\Gamma \actson X$ is said to be \emph{$\mu$-stiff} if every $\mu$-stationary probability measure on $X$ is invariant.  It is said to be \emph{stiff} if it is $\mu$-stiff for all non-degenerate probability measures $\mu$.
\end{defn}
We will sometimes write that a dynamical  system is $\forall$-stiff, rather than stiff, only  to  distinguish it from $\mu$-stiffness for specific $\mu$.

At times, one is able to deduce $\mu$-stiffness for one particular measure $\mu$. This alone is already powerful for applications, as it allows us  to produce an invariant measure in any closed invariant subset. It is also very natural to restrict attention to  measures $\mu$ that satisfy a moment or entropy condition. Such measures are more closely tied to  the group structure and its geometry, and at times, easier to work with. 

We find that $\forall\mu$-statements tend to capture fundamental and robust properties of  dynamical systems. The outstanding example is the characterization of amenability by Kaimanovich and Vershik \cite{KV83} and independently by Rosenblatt \cite{Rosenblatt1981}. A group \(\Gamma\) is amenable if and only if it admits \emph{some} non-degenerate probability measure $\mu$ for which all $\Gamma$ actions are $\mu$-stiff. Crucially, one must allow  for   measures with infinite entropy, as shown by Erschler \cite{Ers04}.
In a sense,  the replacement of the $\mu$-parameter with a $\forall$-quantifier allows us to distinguish intrinsic properties of the dynamical system from artifacts of the particular random walk.
In analogy, a spectral gap for the Markov operator of \emph{some}, or equivalently \emph{all}, non-degenerate measures characterises non-amenability on $\ell^2(\Gamma)$ and property (T) in the universal  unitary representation \cite{Kesten1959,bekka2014kazhdan}.  
In addition to this, several natural operations on measures, e.g. the hitting measure corresponding to a co-recurrent subgroup, inherit no regularity properties even if the initial measure is finitely  supported. \\

There are two relatively straightforward sources of $\forall$-stiffness, one coming from the group ignoring anything about the dynamics, and the other coming from the dynamics ignoring anything about the choice of group.
If the group $\Gamma$ is  of polynomial growth then all $\Gamma$-actions are $\forall$-stiff. Indeed, for finitely generated groups this (and its converse) follows from the characterization of the Choquet--Deny property concerning the absence of nonconstant bounded harmonic functions \cite{DynMal61,Jaworski2004,FHTVF19}. On the other hand, if the group $\Gamma$ is arbitrary but the action is isometric, or more generally distal, $\forall$-stiffness follows as well, as first shown in \cite[Theorem~3.5]{Furs98}.

In  that same paper, Furstenberg proved that the standard action of $\SL{d}{\Z}$ on the torus $\T^d=\R ^d/\Z^d$ is   $\mu$-stiff for a carefully constructed $\mu$-- specifically, one that arises from a discretization process applied to a smooth  measure on $\SL{d}{\R}$ \cite[Theorem~4.2]{Furs98}. He  suggested that this should hold for all non-degenerate measures $\mu$.\footnote{In Furstenberg's words \cite[\S4]{Furs98}, ``It appears likely that the action is stiff with respect to any generating measure, but we haven't been able to prove this.'' Furstenberg only requires generation as a group (rather than semigroup). We address this in  Remark~\ref{rem:group-generation}.}
Our first result shows that this is indeed the case.

Throughout the paper $\cO$ denotes a countably infinite integral domain. We will state our result for the `$\cO$-torus' $\T_\cO^d$ defined as the Pontryagin dual of $\cO^d$.  The classical setting above is obtained simply by taking $\cO=\Z$.

\begin{thm}\label{Thm:SLn}
    Let $d\geq 2$, let $\Gamma$ be a finite-index subgroup of
    $\SL{d}{\cO}$, let $\mu\in\Prob{\Gamma}$ be non-degenerate, and let  $\nu$ be a $\mu$-stationary probability measure on
    $\T_\cO^d$. If for all  $0\ne r\in\cO$ the set of $r$-torsion points $\{x:rx=0\}$ has  $\nu$-measure zero, then $\nu$ is the Haar measure on $\T_\cO^d$. 

    Assume in addition that any non-zero ideal of $\cO$ has finite index. Then
    $\nu$ is a countable convex combination of the Haar measure and the uniform
    measures on finite $\Gamma$-orbits of $\cO$-torsion points. In particular,
    the action of $\Gamma$ on $\T_\cO^d$ is stiff. 
\end{thm}

The main case of interest is when $\cO=\cO_{K,S}$, the ring of $S$-integers of a global field $K$, where $S$ is a (possibly empty, possibly infinite) set of places containing all archimedean places. In this case $\T_\cO^d$ is identified with the `solenoid'  $\bbA^d/(\cO^d)^\bot$ where  $\bbA=\bbA_{K,S}=\prod'_{v\in S}K_v$ is the ring of $S$-adeles and $(\cO^d)^\bot$ is the dual lattice.

When $K$ has characteristic zero, previous results were established for a special class of measures. Benoist and Quint prove $\mu$-stiffness for finitely supported $\mu$. This follows as a consequence of $\mu$-stiffness on homogeneous spaces of the form $G/\Lambda$ \cite{BQ13II}; interestingly, $\forall$-stiffness fails in this setting (see \nameref{sec:negative-results} below).
Bourgain, Furman, Lindenstrauss and Mozes \cite{BFLM11} and,  more generally, He and de Saxc\'e \cite{HdS22}  prove $\mu$-stiffness on the torus $\T^d$ for measures  $\mu$ with finite exponential moments. In fact, they prove  a much stronger statement on effective equidistribution of random walks. For general $\mu$, however, equidistribution may  fail dramatically-- see \nameref{sec:negative-results} below.

Theorem \ref{Thm:SLn} also includes the case when the field of fractions $K$ has positive characteristic, e.g.  $\cO=\F_p[t]$. In such settings, no stiffness results were previously known to our knowledge.  \\

For the convenience of the reader we first present an elementary and  short proof of Theorem~\ref{Thm:SLn} in the special case of $\SL{d}{\Z}\actson \T^d$. We rely on nothing other than the martingale convergence theorem and Weyl's equidistribution theorem. This is done in Section~\ref{sec:elementary}. 
  
The underlying intuition is to exploit  the tension between two competing forces. On the one hand, $\nu$ being $\mu$-stationary implies the following attraction property
\begin{equation}\label{eq:intro-row-convergence}
    \mu^{*n}*\eta*\nu \xrightarrow[n\to\infty]{} \nu, \qquad (\eta\in \Prob{\Gamma}).
\end{equation}
This is a general and well-known property of all stationary measures which easily follows from the martingale convergence theorem, see Proposition \ref{prop:key-recurrence-prop}.
On the other hand, when the action of $\Gamma$ is sufficiently rich, it admits a sequence of elements $\gamma_t\in \Gamma$ whose Cesàro averages $\eta_T=\frac{1}{T}\sum_{t=1}^{T}\delta_{\gamma_t} $ applied to an irrational point $x\in X$  converge to the Haar measure $m_X$. Thus, as long as $\nu$ gives full measure to irrational points we have
\begin{equation}\label{eq:intro-haar-convergence}
    \mu^{*n}*\eta_T*\nu \xrightarrow[T\to\infty]{} \mu^{*n}
*m_X=m_X,\qquad (n\in \N).
\end{equation}
Combining (\ref{eq:intro-row-convergence}) and (\ref{eq:intro-haar-convergence}) one would then conclude that $\nu=m_X$ if only it were possible to interchange the order of limits. For example, in the case of $\Gamma=\GL{d}{\Q}$ one can choose the sequence $\gamma_t=t\cdot I$ which are central and equidistribute on irrationals by Weyl's equidistribution theorem. Stiffness then follows for $\GL{d}{\Q}\actson \bbA^d/\Q^d$. 
In the case of $\Gamma=\SL{d}{\Z}$, we take $\gamma_t$ to be a polynomial family whose linear coefficient belongs to $\Gamma$ (see Lemma~\ref{lem:g_t}). \\

A key observation underlying our approach throughout this work is that, in order to exploit the additive structure of $X$ to its fullest extent, it is worth considering the additive relations among elements of $\Gamma$ arising from its realization in the endomorphism ring $\End{X}$.
This leads us to consider the problem from a  broader perspective, which will  not only provide a  conceptual framework for Theorem \ref{Thm:SLn} but also yield several other consequences. 

Accordingly, we now fix a unital ring $R$ and a multiplicative set $\Gamma\subset R$. The reader may keep in mind the case of a subgroup of $R^*$.
We denote by $\hat R$ the Pontryagin dual of the additive group of $R$,
so that each $\chi\in\hat R$ is a homomorphism from $(R,+)$ to the multiplicative group $S^1$.

\begin{defn}
    We say that the pair $(R,\Gamma)$ is \emph{equidistributing} if there exists
    a sequence of probability measures $p_T$ on $\Gamma$ such that
    \begin{equation}\label{eq:intro-equidistributing}
        \lim_{T\to \infty}\chi(p_T)=0,
    \end{equation}
    for every $\chi\in\hat R$ such that $\chi(1_R)$ is irrational.
\end{defn}

Here $\chi(p_T)$ denotes the pairing
\[
    \chi(p_T)=\langle \chi,p_T \rangle_{\ell^\infty,\ell^1} =\sum_{\gamma\in\Gamma}p_T(\gamma)\chi(\gamma).
\]
Equivalently, for every such $\chi$ we have weak-$*$ convergence
\[
    \chi_*p_T=(\operatorname{ev}_{1_R})_*(p_T*\delta_\chi)=\sum_{\gamma\in\Gamma}p_T(\gamma)\delta_{\chi(\gamma)}
    \longrightarrow m_\T.
\]

Consider now a (discrete) right $R$-module $A$. Its Pontryagin
dual $X=\hat{A}$ is then naturally a compact left $R$-module. Write $\langle a,x\rangle=x(a)$ for the dual pairing, so that $\langle ar,x\rangle=\langle a,rx\rangle$ for $r\in R$.
Say that $x\in X$ is totally irrational if $\langle a,x\rangle$ is irrational
for all $0\ne a\in A$. When $A$ is torsion-free, this is equivalent
to the cyclic group generated by $x$ being dense.
Say that $\nu\in \Prob{X}$ is totally irrational if $\nu$-a.e.
point is totally irrational. We state the criterion here over $\Z$. In Criterion~\ref{thm:equidistribution-criterion} we prove it over any countably infinite integral domain.

\begin{thm}\label{thm:intro-criterion}
    Suppose the pair $(R,\Gamma)$ is equidistributing. Then,
    given any non-degenerate measure $\mu$ on $\Gamma$ and any
    compact metrizable $R$-module $X$, every totally irrational
    $\mu$-stationary probability measure on $X$ is the Haar
    measure $m_X$.
\end{thm}

Therefore,  given a compact abelian group $X$, with dual $A$, showing that every totally irrational stationary measure is Haar reduces to exhibiting a single sequence of probability measures $p_T$ on $\Gamma$ that equidistributes at every $\chi\in \widehat {\End{X}}=\widehat{\End{A}}$ with $\chi(1)$ irrational.  
In the case of $\Gamma=\SL{d}{\Z}$, for instance, this sequence is taken to be the Cesàro averages of the polynomially defined group elements  $\gamma_t$  as explained above.

The measures $p_T$ may also come from a random walk. The point is
that equidistribution for one well-chosen walk suffices to study
stationary measures for all walks. Here the action of $\Gamma$ on $\hat R$ is given by $(g\chi)(r)=\chi(rg)$.

\begin{thm}[One for all]\label{thm:intro-one-for-all}
    Suppose that for some $\kappa\in\Prob{\Gamma}$ we have
    \[
        (\operatorname{ev}_{1_R})_*(\kappa^{*n}*\delta_\chi)
        \longrightarrow m_\T
    \]
    for every $\chi\in\hat R$ such that $\chi(1_R)$ is irrational.
    Then for every non-degenerate $\mu\in\Prob{\Gamma}$ and every
    compact metrizable $R$-module $X$, every totally irrational
    $\mu$-stationary probability measure on $X$ is the Haar measure $m_X$.
    The same holds for convergence in Cesàro averages.
\end{thm}

This follows from Theorem~\ref{thm:intro-criterion} by taking
$p_n=\kappa^{*n}$ or the corresponding Cesàro averages.
We may also take a random walk on
$\Gamma\times\Gamma$ acting on $\hat R$ by $((g,h)\chi)(r)=\chi(g^{-1}rh)$.

For instance, take $R=\mathrm{Mat}_d(\Z)$, so that $\hat R=\T^{d^2}$.
Applying the equidistribution results of He and de
Saxc\'e \cite{HdS22,HdS25} to a suitably chosen random walk on $\Gamma\times\Gamma$
acting on this torus or one of its quotients gives the following consequence
(see Remark~\ref{rem:one-for-all-two-sided} and Sections~\ref{sec:one-for-all} and~\ref{sec:rational-points}).
Recall that an action on a vector space is strongly irreducible if
every finite-index subgroup acts irreducibly.
\begin{Cor}\label{cor:intro-zariski}
    Let $d\geq2$ and let $\Gamma<\GL{d}{\Z}$. Suppose that $\Gamma$
    acts strongly irreducibly on $\R^d$, or that it acts strongly
    irreducibly on $\Q^d$ and the identity component of its Zariski
    closure is semisimple without compact factors. Then the action
    of $\Gamma$ on $\T^d$ is stiff.
\end{Cor}
This applies in particular to Zariski-dense subgroups of $\SL{d}{\Z}$.
We also show (see Theorem~\ref{thm:unipotent-stiffness}) that the action of $\Gamma<\SL{d}{\Z}$ on $\T^d$ is stiff if $\Gamma$
acts irreducibly on $\Q^d$ and contains a non-trivial unipotent element. No assumptions on the Zariski closure of $\Gamma$ are required. In this case, a similar argument to that of Theorem \ref{Thm:SLn} can be adopted, with a concrete polynomial sequence of group elements. 
To our knowledge, this
gives new examples of stiffness, even for finitely supported measures.

The one-for-all argument also applies to actions on nilmanifolds. In this case the
coupling of Section~\ref{sec:framework} is supported on another 
compact nilmanifold which plays the role of $\widehat R$ above.
We apply the theorem of Benoist and Quint to a finitely supported
auxiliary walk on this nilmanifold.

\begin{thm}\label{thm:nilmanifolds}
    Let $N$ be a connected simply connected nilpotent Lie group,
    $\Lambda<N$ a lattice and $\Gamma$ a group of automorphisms of
    $N$ preserving $\Lambda$. Let $G$ be the Zariski closure of
    $\Gamma$ in $\mathrm{GL}(\operatorname{Lie}(N))$. Suppose that
    the Zariski identity component $G^\circ$ is semisimple without
    compact factors. Then the action of $\Gamma$ on $N/\Lambda$ is stiff.
\end{thm}

For $G$ Zariski connected and $\mu$ finitely supported, this is
precisely the setting of Benoist and Quint \cite[Corollary~1.3]{BQ13II}.
Theorem~\ref{thm:nilmanifolds} applies, for instance, to the action of $\SL{2}{\Z}$ on the
three-dimensional Heisenberg nilmanifold $H(\R)/H(\Z)$.

\subsection*{Negative results}\label{sec:negative-results}
The results above might give the reader the impression that once
an action is known to be $\mu$-stiff for some measure, it should be stiff for all. This is by no means
the case.

In a work in preparation \cite{FVprep}, we show that $\Gamma\actson X$ is stiff if and only if
every orbit-proximal point of $\Prob{X}$ is fixed
(see Definition~\ref{def:orbit-proximal}). If $X$ itself admits an
orbit-proximal point which is not fixed, one can find a non-degenerate $\mu$ of
finite entropy and a $\mu$-stationary measure $\nu$ on $X$ which is,
in a sense, as far as possible from being invariant. Namely, $\nu$ is
$\mu$-proximal, i.e., $(X,\nu)$ is a non-trivial factor of the
Poisson boundary of $(\Gamma,\mu)$.

In \cite{FVprep} we show that the following actions are \emph{not} stiff. In fact, in each of them we show the much stronger statement that a non-trivial factor of the Poisson boundary can be implemented on that system.
\begin{enumerate}
    \item \emph{(Homogeneous)} The action of any finitely generated Zariski-dense subgroup of
    $G$ on $G/\Lambda$ by left translations, where $G$ is a connected
    non-compact simple Lie group with trivial centre and $\Lambda<G$
    is a cocompact lattice. By Benoist and Quint \cite[Theorem~1.1]{BQ13II}
    these actions are $\mu$-stiff for every finitely supported
    non-degenerate $\mu$.

    \item \emph{(Affine)} The action on $\T^d$, $d\geq 2$, generated by $\SL{d}{\Z}$
    and the translations by $\alpha\Z^d$ for a fixed irrational
    $\alpha$. For finitely supported non-degenerate $\mu$, He,
    Lakrec and Lindenstrauss \cite{HLL22} prove equidistribution
    starting at every point. 
    \item \emph{(Chabauty)} The conjugation action of $\Gamma=\SL{d}{\Z}$, $d\geq 3$,
    on its Chabauty space $\Sub{\Gamma}$. This action is $\mu$-stiff
    for every Furstenberg measure $\mu$ by \cite[Theorem~E]{BH21}.
    \item \emph{(Toral automorphisms)} The action on $\T^4=\T^2\times\T^2$ of the solvable subgroup of
    $\SL{4}{\Z}$ generated by
    $T(x,y)=(Ax,y)$ and $U(x,y)=(x+y,y)$, where
    $A=\bigl(\begin{smallmatrix}2&1\\1&1\end{smallmatrix}\bigr)$.
    The action is $\mu$-stiff for the uniform law on
    $\{T,T^{-1},U,U^{-1}\}$, and fails to be $\mu$-stiff for another
    law with the same support. Non-amenable examples exist as well.
\end{enumerate}

Finally, the equidistribution result of
\cite{BFLM11} fails rather dramatically without a moment assumption. Indeed we show in \cite{FVprep} that for every totally irrational $x\in\T^d$ there exists a symmetric probability measure $\mu$ of finite entropy and full support on $\SL{d}{\Z}$ such that random walks converge to $0$ almost surely.

\subsection*{Outline}
In Section~2 we recall the very few facts about stationary measures that we need. Section~\ref{sec:elementary} gives an elementary proof of stiffness for the action of $\SL{d}{\Z}$ on $\T^d$. In Section~\ref{sec:framework} we take a step back and develop the general framework, including the equidistribution criterion and the one-for-all principle. Section~\ref{sec:weyl} constructs explicit equidistributing polynomial sequences, and Section~\ref{sec:one-for-all} gives an application to random walks on tori. In Section~\ref{sec:rational-points} we deal with rational points and complete the proofs of Theorem~\ref{Thm:SLn} and Corollary~\ref{cor:intro-zariski}. Section~\ref{sec:nilmanifolds} extends the argument to nilmanifolds. We close with an appendix on how the project came about.

\subsection*{Notation}
We write abelian groups additively, with the only exceptions being in the introduction.   In particular, $\T=\R/\Z$ is considered additively. The
dual  of a locally compact abelian group $X$ is denoted by $\hat{X}$, and consists of all 
continuous (additive) homomorphisms  from $X$ to $\T=\R/\Z$. We denote the  pairing by $\langle a,x\rangle=a(x)$. The
Fourier transform of a probability measure $\nu$ on $X$ is therefore written as
\[
    \widehat\nu(a)=\int_X e^{2\pi i \langle a,x\rangle}\,d\nu(x),\qquad a\in\hat X.
\]

We assume that the acting semigroup $\Gamma$
has an identity acting trivially on $X$. When $\Gamma$ is a multiplicative
set in a unital ring $R$, it is assumed that $1_R\in\Gamma$. There is no loss of generality in doing so as 
we may always adjoin an identity and replace $\mu$ by $(\mu+\delta_1)/2$;
this  changes neither  stationarity nor
 invariance.

\subsection*{Acknowledgements}
The second author thanks Emmanuel Breuillard, Tal Cohen and
Ferdinand Jacobé de Naurois for helpful discussions.
AI assistance played a meaningful role in the development of this paper. See \nameref{sec:epilogue}, for further details.

\section{Stationary dynamics}
In this preliminary section we cover two basic facts on stationary measures.
Let $\Gamma$ be a countable discrete semigroup, and let $\mu\in\Prob{\Gamma}$. 
By a $\mu$-random walk we mean the sequence of $\Gamma$-valued random variables
\[
    w_n=\gamma_1 \cdot...\cdot\gamma_n,\qquad \text{where } \gamma_i\sim\mu \text{ i.i.d.}
\]
The law of $w_n$ is therefore the $n$-fold convolution power $\mu^{*n}$. The semigroup generated by the support of $\mu$ is denoted by $\Gamma_\mu$.  When $\Gamma_\mu=\Gamma$ we say that  $\mu$ is non-degenerate. This is equivalent to saying that any element of $\Gamma$ has a positive chance of being reached in a $\mu$-random walk.

Let $X$ be a topological space endowed with a continuous action $\alpha:\Gamma\times X\to X$. The convolution operation between a measure $\mu$ on $\Gamma$ and a measure $\nu$ on $X$, written as $\mu*\nu$, is defined as the composition of the maps
\[
    \Prob{\Gamma}\times \Prob{X}\hookrightarrow \Prob{\Gamma \times X}\xrightarrow[]{\alpha_*} \Prob{X}
\]
where the first map takes a pair of measures to their product. We say that $\nu$ is $\mu$-stationary if $\mu*\nu=\nu$. It is ergodic if every $\Gamma$-invariant measurable set has measure either $0$ or $1$.

The most important  property of stationary measures used in  this paper is their asymptotic stability under perturbations by  elements of $\Gamma_\mu$.
\begin{prop}\label{prop:key-recurrence-prop}
Assume that $\mu\in \Prob{\Gamma}$ is non-degenerate, and $\nu\in \Prob{X}$ is $\mu$-stationary. 
    For any $\eta \in \Prob{\Gamma}$  we have weak-* convergence
    \[
        \mu^{*k}*\eta*\nu\to \nu.
    \]
\end{prop}
\begin{proof}
    It suffices to consider the case where $\eta$ is the Dirac measure $\delta_f$ for $f\in \Gamma$. The general case follows by the dominated convergence theorem.
    Let $\varphi\in C_b(X)$ continuous bounded function, and let $w_n\in \Gamma$  be a $\mu$-random walk.  The assumption that $\nu$ is $\mu$-stationary translates to the  sequence of random variables $M_n=\int \varphi (w_nx)d\nu$  forming a martingale. This martingale is uniformly bounded by $\|\varphi\|_\infty $, and as such, converges in $L^1$. In particular,  for any fixed $r\in \N$ we have    
    \begin{equation} \label{eq:martingale}
                 \mathbb{E}|M_n-M_{n+r}|\to 0.
    \end{equation}
    
    Fix $f\in \Gamma$ and take $r$ for which $\mu^{*r}(f)>0$. We get
    \begin{equation}\label{eq:using-martingale}
    \begin{aligned}
            \frac{1}{\mu^{*r}(f)}\mathbb{E}|M_n-M_{n+r}| &\geq \E\left [ \left | M_n-M_{n+r}\right| \;\mid\; \gamma_{n+1}\cdot ...\cdot \gamma_{n+r}=f \right ]\\ 
            &=\E \left[ \left| \int_X  \varphi (w_nx) d\nu  -\int _X\varphi (w_n fx)d\nu \right| \right]\\
            & \geq 
            \left| \E \int_X  \varphi (w_nx) d\nu  -\E \int _X\varphi (w_n fx)d\nu \right|\\
            & = \left| \int_X \varphi d \nu -\int_X \varphi d(\mu^{*n}*f_*\nu)  \right|.
    \end{aligned}
    \end{equation}
    The first line is an application of the law of total expectation,  the second line uses independence between $w_n$ and the $\gamma_{n+i}$, the third line is the triangle inequality, and the last line uses that $\mu^{*n}*\nu=\nu$. It follows from (\ref{eq:martingale}) and (\ref{eq:using-martingale}) that
    \[
        \int \varphi d(\mu ^{*n}*f_*\nu )\to  \int \varphi d\nu.
    \]
    As $\varphi\in C_b(X)$ was arbitrary, the statement follows.
    Observe that the argument in fact applies to any bounded Borel function $\varphi$.
    \end{proof}

   The attraction property of the preceding proposition is the only property of stationary measures we need.  We also use one further property and give a nonstandard proof to show that it, too, follows from the attraction property.  
    \begin{prop}\label{prop:countable-stiff}
        Suppose that $\Gamma$ is a group, $X$ is a countable discrete space and $\mu\in\Prob{\Gamma}$ is non-degenerate. Then every $\mu$-stationary probability measure on $X$ is $\Gamma$-invariant and supported on a union of finite $\Gamma$-orbits. If it is ergodic, it is uniform on a single such orbit.  
    \end{prop}
    \begin{proof}
        Regard a $\mu$-stationary measure $\nu$ as an element
        of $\ell^2(X)$. Fix $g\in\Gamma$ and set $f=\frac12(\nu+g_*\nu)$.
        By Proposition~\ref{prop:key-recurrence-prop},
        $\mu^{*n}*f\to\nu$ pointwise.
        Thus by Fatou's lemma and since convolution by $\mu$ is a
        contraction on $\ell^2(X)$,
        \[
            \|\nu\|_2\leq\liminf_n\|\mu^{*n}*f\|_2
            \leq\|f\|_2\leq\|\nu\|_2.
        \]
        Hence $\|f\|_2=\|\nu\|_2$. As $\|g_*\nu\|_2=\|\nu\|_2$, equality implies $g_*\nu=\nu$.
        Thus $\nu$ is invariant. In particular, every point of
        positive mass has finite orbit, and the assertion follows.
    \end{proof}
\section{Stiffness of \texorpdfstring{$\SL{d}{\Z}\actson \T^d$}{SL(d,Z) acting on the d-torus}}\label{sec:elementary}

The point of this section is to provide a complete and elementary proof for the case of the group $\mathrm{SL}_d(\Z)$ acting on $\T^d$, where $d\geq 2$. In the proof we will put emphasis on brevity and elementarity, at the expense of having some of the ideas appear somewhat unmotivated.  In the next sections however, we will introduce a more abstract framework in which the proof, when revisited, may seem more natural.

    \begin{lem} \label{lem:g_t}
        There exist $D\in \N$ and matrices $f_0,...,f_D\in \mathrm{Mat}_d(\Z)$ with the following properties:
        \begin{enumerate}
            \item $f_i\in \mathrm{SL}_d(\Z)$ for at least one $i=1,...,D$
            \item For every $t\in \N $, the element $g_t=\sum_{i=0}^Dt^if_i$ belongs to $\mathrm{SL}_d(\Z)$
        \end{enumerate}
    \end{lem}
    \begin{proof}
        Define 
    \begin{equation} \label{eq:g_t}
        g_t=\prod_{i=1}^{d} (1+tE_{i,i+1}) \in \mathrm{SL}_d(\Z).
    \end{equation}
    Here $E_{i,j}$ denotes the matrix with $1$ at the $(i,j)$ coordinate and $0$ elsewhere (indices taken $\mod d$).
    Expanding this expression one obtains a polynomial expression of the form
    \[
        g_t=f_0+f_1t+...+f_d t^d, \qquad f_i \in \mathrm{Mat}_d(\Z).
    \]
    Observe that  $f_1$ is the permutation matrix $\sum _i E_{i,i+1}$ which belongs to $\mathrm{SL}_d(\Z) $ if $d$  is odd. In the even case, simply replace $E_{1,2}$ with its negative $-E_{1,2}$ in (\ref{eq:g_t}).
    \end{proof}

Recall that  $\nu \in \Prob{\T^d}$ is said to be totally irrational if $\nu$-a.e. point  satisfies no non-trivial linear equations over $\Z$. Equivalently, for every $a\in \Z^d \backslash{}\{0\}$, the set of $x$ with $\langle a,x\rangle\in\Q/\Z$ has $\nu$-measure zero. Here $\langle a,x\rangle=\sum_i a_i x_i$ in $\R/\Z$.

\begin{thm}\label{thm:totally-irrational-torus}
    Let $\mu$ be a non-degenerate probability measure on $\mathrm{SL}_d(\Z)$. Then the Haar measure on $\T^d$ is the unique totally irrational $\mu$-stationary measure. 
\end{thm}

\begin{proof}
    
    Denote $\Gamma =\mathrm{SL}_d(\Z)$ and $X=\T^d$.    Fix a sequence of group elements $g_t=\sum_{i=0}^{D}f_i t^i\in \Gamma$ as provided in Lemma \ref{lem:g_t}. In particular $f_{i_0}\in \Gamma$ for some $1\leq i_0\leq D$.
    
    Let $\mu\in \Prob{\Gamma}$ be non-degenerate, and let $\nu\in \Prob{X}$ be a totally irrational  $\mu$-stationary measure.   Let $w_n\in \Gamma$ be a $\mu$-random walk and let $x$ be a random  point in $X$ with law $\nu$ independent of the walk. 
    Consider the random tuple $(w_nf_ix)_{i=0}^D\in X^{D+1}$. Up to passing to a subsequence we may assume, by compactness, that it converges in law (that is weak-* convergence of the corresponding measures) to a  random tuple $(z_i)_{i=0}^{D}$. Since $f_{i_0}\in \Gamma$ and $\mu$ is non-degenerate, the law of $z_{i_0}$ is $\nu$ by Proposition \ref{prop:key-recurrence-prop}, and in particular, $z_{i_0}$ is totally irrational almost surely. (We do not claim any information on the laws of the other $z_{i}$ or that these random variables are independent.) For each $t\in \N$, we consider the linear combination 
    \[
        z(t):=\sum_{i=0}^D t^i z_i.
    \]
    By continuity, for each fixed $t$ we have convergence in law
    \[
        w_n g_tx=\sum_{i=0}^D t^i w_n f_i x\xrightarrow[n\to\infty]{\mathrm{law}} z(t).
    \]
    Since $g_t\in \Gamma$, the law of $z(t)$ is in fact $\nu$, by Proposition \ref{prop:key-recurrence-prop}.  
    
    We have so far constructed for each $t$ a random variable $z(t) \in X$, each with law  $\nu$. Together with the observation that $z_{i_0}$ is totally irrational almost surely, this is all that is needed to conclude that $\nu$ must be the Haar measure. To that end it suffices to show  the vanishing of each non-trivial Fourier coefficient, that is to show
    \[
        \hat{\nu}(a)=\E [e^{2\pi i\langle a,x\rangle}]=0,\qquad \forall a\in \Z^d \backslash\{0\}.  
    \]
    Fix such an $a$, and let
    \[
        p(t)=\langle a,z(t)\rangle=\sum_{i=0}^D\langle a,z_i\rangle t^i.
    \]
    This is a (random) polynomial expression over $\T$, with at least one non-constant coefficient being irrational, almost surely. By Weyl's equidistribution theorem we therefore have
    \begin{equation}
    \begin{aligned}
       \frac{1}{T}\sum_{t=1}^T e^{2\pi i p(t)}\to 0\qquad\text{almost surely}.
    \end{aligned}
    \end{equation}
    Using that $x$ and each and every $z(t)$ have the same law $\nu$ (and dominated convergence for the last step) we obtain
    \begin{equation}
    \begin{aligned}
        \hat{\nu}(a)=\frac{1}{T}\sum_{t=1}^T\E\left[e^{2\pi i\langle a,z(t)\rangle} \right]
         =\E \left[ \frac{1}{T}\sum_{t=1}^T e^{2\pi i p(t)} \right]\to 0. 
    \end{aligned}
    \end{equation}
Hence $\hat{\nu}(a)=0$ for every $a\in \Z^d \backslash{} \{0\}$, so that $\nu$ is the Haar measure on $\T^d$. 
\end{proof}

To get stiffness from Theorem \ref{thm:totally-irrational-torus} one needs to take care of the rational points, which is quite standard. 
\begin{lem}\label{lem:rational-torus}
    Let $\mu$ be a non-degenerate probability measure on $\mathrm{SL}_d(\Z)$ and let $\nu$ be a $\mu$-stationary probability measure on $\T^d$. If $\nu$ is not totally irrational, then $\nu(\Q^d/\Z^d)>0$.
\end{lem}

\begin{proof}
    Denote $\Gamma=\mathrm{SL}_d(\Z)$ and $X=\T^d$. For $x\in X$ set
    \[
        \Ann_{\Z^d}(x)=\{a\in\Z^d:\langle a,x\rangle=0\},\qquad
        V_x=\Ann_{\Z^d}(x)\otimes_{\Z}\Q\subseteq\Q^d.
    \]
    Thus $v\in\Q^d$ belongs to $V_x$ if and only if $nv\in\Ann_{\Z^d}(x)$ for some $n\geq 1$. This defines a Borel map from $X$ into the Grassmannian $\mathrm{Gr}(\Q^d)$ of all $\Q$-subspaces of $\Q^d$. The latter is a countable space and is taken with the discrete Borel $\sigma$-algebra. Since $V_{gx}=(g^t)^{-1}V_x$, the map $x\mapsto V_x$ is equivariant for the contragredient action. The pushforward  of $\nu$ is therefore a $\mu$-stationary measure on a countable space, and as such, is supported on a union of finite $\Gamma$-orbits by Proposition \ref{prop:countable-stiff}.   

    If $V<\Q^d$ has finite orbit, its stabilizer has finite index in $\Gamma$ and hence acts irreducibly on $\Q^d$. Thus for $\nu$-a.e. $x$ we have either $V_x=\{0\}$ or $V_x=\Q^d$. The former amounts to $x$ being totally irrational, and the latter to $x$ being rational. Since $\nu$ is not totally irrational, the latter must occur with positive probability.
\end{proof}
\begin{Cor}
    The action of $\mathrm{SL}_d(\Z)$ on $\T^d$ is stiff.
\end{Cor}
\begin{proof}
    By ergodic decomposition it suffices to consider an ergodic $\mu$-stationary probability measure $\nu$. If $\nu$ is totally irrational, then it is the Haar measure by Theorem \ref{thm:totally-irrational-torus}. Otherwise, by Lemma \ref{lem:rational-torus}, the invariant set $\Q^d/\Z^d$ has positive measure, and hence full measure by ergodicity. It follows from Proposition \ref{prop:countable-stiff} that $\nu$ is the uniform measure on a finite orbit. In either case $\nu$ is invariant.
\end{proof}
\section{A general framework}\label{sec:framework}
Let us recall the first steps in the proof of Theorem~\ref{thm:totally-irrational-torus}. We considered a $\mu$-random walk $w_n\in\Gamma=\SL{d}{\Z}$ and, independently of the walk, a random point $x\in X=\T^d$ with $\mu$-stationary law $\nu$. For certain $f\in \End{\Z^d}$, we considered the sequence $w_nfx$ and extracted a  limit point $z_f$ in law. In fact, by compactness of $(\T^d)^{\End{\Z^d}}$, we may take a joint limiting law of all such sequences. The two crucial properties of the $z_f$ are linearity,
\[
    z_{f_1+f_2}=z_{f_1}+z_{f_2},\qquad  f_1,f_2\in \End{\Z^d},
\]
and the fact that for group elements we recover the original distribution,
\[
    \mathrm{Law}(z_g)=\nu \qquad (g\in \Gamma).
\]
The purpose of this section is to develop this idea in a systematic fashion. Our equidistribution criterion will then arise naturally. But first, we need to refine the notion of irrationality.

\subsection*{Notions of irrationality}
Let
$\cO$ be our fixed countably infinite integral domain. Denote the Pontryagin dual
of its (discrete) additive group by
\[
    \T_{\cO}=\hat{\cO}=\Hom(\cO,\T).
\]
Scalar multiplication on the compact $\cO$-module $\T_{\cO}$ is given by
\[
    (s\theta)(t)=\theta(st),\qquad s,t\in \cO,\ \theta\in\T_{\cO}.
\]
We use the map
\[
    \mathrm{e}_{\cO}\colon\T_{\cO}\longrightarrow S^1,\qquad
    \mathrm{e}_{\cO}(\theta)=e^{2\pi i\theta(1)}.
\]
We omit the subscript $\cO$ from $\mathrm{e}_{\cO}$ when it is clear from the context.

Given any topological $\cO$-module $M$, consider the dual topological $\cO$-module
\[
    M^\vee:=\Hom_{\cO}(M,\T_{\cO}),
\]
where the homomorphisms are understood to be $\cO$-linear and continuous. If
$\chi\in M^\vee$, then $\mathrm{ev}_1\circ\chi\in\hat{M}$.
In the other direction, any $\chi\in\hat{M}$ gives rise to an
element $\tilde{\chi}\in M^\vee$ defined by
\[
    \tilde{\chi}(x)(s)=\chi(sx),\qquad x\in M,\ s\in \cO.
\]
The two maps are inverses of one another, and therefore $\hat{M}$ and $M^\vee$ are
naturally isomorphic as topological $\cO$-modules.
We will nevertheless use the two different notations to avoid
ambiguities. The advantage of the latter is that it makes the
$\cO$-module structure more apparent, and so we will mostly stick
with it.
In particular, we will make frequent use of the $\cO$-bilinear
Pontryagin pairing
\[
    \langle\cdot,\cdot\rangle:M^\vee\times M\longrightarrow\T_{\cO},
    \qquad \langle a,x\rangle=a(x).
\]
When $\cO=\Z$ we have $\T_\Z=\T$ and recover the usual Pontryagin
duality. In the notation of Section~\ref{sec:elementary},
$\langle a,x\rangle$ is the dot-product $a\cdot x$ for $a\in\Z^d$ and $x\in\T^d$.

For a subset of either module in this pairing, we write $\Ann$ for its
annihilator in the other module. For $L\subseteq M$, for instance,
\[
    \Ann_{M^\vee}(L)=\{a\in M^\vee:\langle a,x\rangle=0\text{ for every }x\in L\}.
\] If $L$ is a closed $\cO$-submodule of $M$,
then $\Ann_{M^\vee}(L)$ identifies with $(M/L)^\vee$.

\begin{defn}
    Let $X$ be a compact $\cO$-module. A point $x\in X$ is said to
    be \emph{$\cO$-rational} if it is contained in a proper closed
    $\cO$-submodule of $X$, and is said to be \emph{$\cO$-irrational}
    otherwise.
\end{defn}

It follows easily from Pontryagin duality that the following
conditions on a point $x\in X$ are equivalent.
\begin{itemize}
    \item $x$ is $\cO$-irrational.
    \item The cyclic $\cO$-submodule $\cO x$ is dense in $X$.
    \item $\langle a,x\rangle\ne 0$ for every
    $a\in X^\vee\setminus\{0\}$.
    \item The homomorphism $X^\vee\to\T_{\cO}$, $a\mapsto\langle a,x\rangle$, is injective.
\end{itemize}

In particular, since $\T_{\cO}^\vee\cong \cO$, a point $\theta\in\T_{\cO}$
is $\cO$-irrational if and only if it is not a $\cO$-torsion point,
that is,
\[
    s\theta\ne0\qquad\text{for every }s\in \cO\setminus\{0\}.
\]
More generally, if $X^\vee$ is torsion-free as a $\cO$-module
then $x\in X$ is $\cO$-irrational if and only if
$\langle a,x\rangle\in\T_{\cO}$ is $\cO$-irrational for every
$a\in X^\vee\setminus\{0\}$.

Of particular interest to us are the compact $\cO$-modules
$\T_{\cO}^d$. A point $x=(x_1,\ldots,x_d)\in\T_{\cO}^d$ is
$\cO$-irrational precisely when its coordinates satisfy no
non-trivial linear relation over $\cO$, namely,
\[
    \langle a,x\rangle\ne0
    \qquad\text{for every }a=(a_1,\ldots,a_d)\in \cO^d\setminus\{0\}.
\]
Note that when $\cO=\Z$, this coincides with the usual notion of
an irrational element of $\T$, or of a totally irrational element
of $\T^d$ as used in Section~\ref{sec:elementary}.

Another important case is $\cO=\F_p[t]$. By fixing
a non-trivial character $(\F_p,+)\to\T$ we get an 
identification
\[
    \T_{\cO}\cong
    \F_p((t^{-1}))/\F_p[t]
    \cong t^{-1}\F_p[[t^{-1}]],
\]
where, for $a\in \cO$ and $\theta\in\hat{\cO}$, the value $\theta(a)\in\T$ is the image under the above character of the coefficient of $t^{-1}$ in $a\theta$. Addition of characters thus corresponds to addition of Laurent series.
Thus an element
\[
    \theta=\sum_{j=1}^{\infty}\theta_jt^{-j}\in\T_{\cO}
\]
is $\cO$-irrational if and only if $\theta\notin\F_p(t)$, or
equivalently, if the sequence of its coefficients is not
eventually periodic.
Indeed, under the identification of $\Z$-modules 
$\T_{\cO}\cong\prod_{\N}\F_p$, multiplication by $t$ is simply the
left shift, and being annihilated by a non-zero polynomial
amounts to satisfying a linear recurrence over $\F_p$.
More generally, a point
$x=(x_1,\ldots,x_d)\in\T_{\cO}^d$ is $\cO$-irrational if and only if $1,x_1,\ldots,x_d$
are linearly independent over $\F_p(t)$, where we view the
$x_i$ as Laurent series as above.

\begin{defn}
    A measure $\nu$ on a compact $\cO$-module  $X$ is said to be \emph{$\cO$-irrational} if
    almost every point is $\cO$-irrational.
\end{defn}

In the cases of interest to us, the Haar measure is
$\cO$-irrational, but this is not always the case.

\begin{lem}
    Let $X$ be a compact metrizable $\cO$-module. Then the
    following are equivalent.
    \begin{enumerate}
        \item The Haar measure $m_X$ is $\cO$-irrational.
        \item $X$ has no non-trivial finite continuous
        $\cO$-module quotient.
        \item $X^\vee$ has no non-trivial finite $\cO$-submodule.
    \end{enumerate}
    In particular, $m_X$ is $\cO$-irrational whenever $X^\vee$
    is torsion-free as a $\cO$-module.
\end{lem}

\begin{proof}
    The equivalence of (2) and (3) follows from Pontryagin
    duality. Clearly, (1) implies (2), since the kernel of
    any non-trivial finite quotient is a proper closed
    $\cO$-submodule of positive Haar measure.

    Conversely, suppose that (2) holds. Then every proper
    closed $\cO$-submodule of $X$ has infinite index and hence
    Haar measure zero. Since the set of $\cO$-rational points
    is precisely
    $
        \bigcup_{a\in X^\vee\setminus\{0\}}\ker a,
    $
    and $X^\vee$ is countable, the assertion follows. The last assertion uses that $\cO$ is
    infinite.
\end{proof}

\begin{defn}
We say that an action of a semigroup $\Gamma$ on a compact $\cO$-module $X$ by continuous $\cO$-linear maps is \emph{$\mu$-Haar-stiff} if every $\cO$-irrational $\mu$-stationary probability measure on $X$ is Haar. The action is \emph{Haar-stiff} if it is $\mu$-Haar-stiff for every non-degenerate $\mu\in\Prob{\Gamma}$.
\end{defn}

\subsection*{The coupling space}

Fix a unital (discrete) $\cO$-algebra $R$, by which we mean a unital ring together with a fixed unital embedding $\cO\hookrightarrow Z(R)$.  
Let $A$ be a (discrete) right $R$-module and let $X=A^\vee$ be the corresponding compact left $R$-module, with the action given by $\langle a,rx\rangle=\langle ar,x\rangle$. We identify $A$ with $X^\vee$ via $a(x)=\langle a,x\rangle$.

Consider the space of $\cO$-module homomorphisms
\[
    H=\operatorname{Hom}_{\cO}(R,X)\subset X^R.
\]
It is closed in $X^R$, and hence compact when equipped with the topology of pointwise convergence. For $r\in R$, let $\operatorname{ev}_r:H\rightarrow X$
denote evaluation at $r$.

The action of $R$ on $X$ determines a continuous map
\[
    \Theta:R\times X\longrightarrow H,
    \qquad
    \Theta(g,x)(r)=grx.
\]
For any $\eta\in \Prob{R}$ and $\nu\in \Prob{X}$ we have
\begin{equation}\label{eq:eval}
    (\operatorname{ev}_r)_*\Theta_*(\eta\otimes\nu)
    =\eta*(r_*\nu).
\end{equation}

Recall that for $\mu\in\Prob{R}$ we have $\Gamma_\mu$ denoting the multiplicative set generated by the support of $\mu$.

\begin{prop}\label{prop:stationary-coupling}
Let $\mu\in\Prob{R}$ and suppose that $\nu$ is a $\mu$-stationary probability measure on $X$. Then there exists a probability measure $\Lambda$ on $H$ such that
\[
    (\operatorname{ev}_\gamma)_*\Lambda=\nu
    \qquad\text{for every }\gamma\in\Gamma_\mu.
\]
\end{prop}

\begin{proof}
Set
\[
    \Lambda_n=\Theta_*(\mu^{*n}\otimes\nu).
\]
For every $\gamma\in\Gamma_\mu$ we have
\[
    (\operatorname{ev}_\gamma)_*\Lambda_n
    =\mu^{*n}*(\gamma_*\nu)
    \longrightarrow\nu
\]
by Proposition~\ref{prop:key-recurrence-prop} applied to $\Gamma_\mu$ and by \eqref{eq:eval}.

Since $H$ is compact, we may choose a weak-$*$ accumulation point
$\Lambda$ of $(\Lambda_n)$. Continuity of the evaluation maps gives
\[
    (\operatorname{ev}_\gamma)_*\Lambda=\nu
    \qquad
    (\gamma\in\Gamma_\mu).
\]
\end{proof}
If desired, though not required, $\Lambda$ can be taken to be the ultralimit of $\Lambda_n$ along a fixed non-principal ultrafilter. The advantage of doing so is that it makes the assignment $X\to (H,\Lambda)$ natural in $X$.

We refer to such a measure $\Lambda$ as a \emph{coupling associated to $\mu$ and $\nu$}. Under the restriction map
\[
    H=X^R\longrightarrow X^{\Gamma_\mu},
\]
its pushforward is a self-coupling of $(X,\nu)$ indexed by $\Gamma_\mu$, in the sense that every coordinate marginal is equal to $\nu$.

\subsection*{Criterion for Haar-stiffness}

Fix now a multiplicative set $\Gamma$ in the unital $\cO$-algebra $R$.
For $p_T\in\Prob{\Gamma}$ and $\chi\in R^\vee$ we have
\[
    \chi_*p_T=(\operatorname{ev}_{1_R})_*(p_T*\delta_\chi)
    =\sum_{\gamma\in\Gamma}p_T(\gamma)\delta_{\chi(\gamma)},
\]
since $(\gamma\chi)(1_R)=\chi(\gamma)$.

\begin{defn}
We say that the pair $(R,\Gamma)$ is \emph{equidistributing} if there exists a sequence of probability measures
$p_T\in\Prob{\Gamma}$ such that
\begin{equation} \label{eq:equidistribution-definition}
    \chi_*p_T\xrightarrow[T\to \infty]{} m_{\T_{\cO}}
\end{equation}
for every $\chi\in R^\vee$ such that $\chi(\gamma)$ is $\cO$-irrational for all $\gamma\in\Gamma$.
\end{defn}

Equation (\ref{eq:equidistribution-definition}) is equivalent to
\[
    \chi(p_T):=\sum_{\gamma\in\Gamma}p_T(\gamma)\,\mathrm{e}(\chi(\gamma))
    \longrightarrow 0.
\]
Indeed, the non-trivial characters of $\T_{\cO}$ are precisely the maps
$\theta\mapsto\theta(s)$ with $0\ne s\in\cO$. The corresponding Fourier
coefficient of $\chi_*p_T$ is $(s\chi)(p_T)$, and $s\chi$
satisfies the same irrationality assumption as $\chi$.
Note,  moreover, that we may always take the measures $p_T$ to be finitely supported.

Equidistribution is independent of the ambient ring, and is inherited from subgroups. The following is immidate from the definition. 
\begin{lem}\label{lem:equidistribution-heredity}
    If
    $B$ is a unital $\cO$-subalgebra of $R$ containing $\Gamma$, then
    $(B,\Gamma)$ is equidistributing if and only if $(R,\Gamma)$ is.
    Moreover, if $\Delta\subseteq\Gamma$ is a multiplicative set and $(R,\Delta)$
    is equidistributing, then so is $(R,\Gamma)$. In both cases the same
    sequence $(p_T)$ works.
\end{lem}
We may now state the equidistribution criterion.
\begin{criterion}[Equidistribution criterion]\label{thm:equidistribution-criterion}
Suppose that $(R,\Gamma)$ is equidistributing. Let $A$ be a
$\cO$-torsion-free discrete right $R$-module and let
$X=A^\vee$. Then the action of $\Gamma$ on $X$ is Haar-stiff.
\end{criterion}

\begin{proof}
Let $\mu\in\Prob{\Gamma}$ be non-degenerate and let $\nu$ be an
$\cO$-irrational $\mu$-stationary probability measure on $X$.
Choose $\Lambda$ as provided in Proposition~\ref{prop:stationary-coupling}. 

Fix $0\ne a\in A=X^\vee$. For $\gamma\in \Gamma$ we have $(\operatorname{ev}_\gamma)_*\Lambda=\nu$. Therefore $\phi(\gamma)$ is
$\cO$-irrational for 
$\Lambda$-almost every $\phi$. As $\Gamma$ is countable, this holds for all $\gamma\in \Gamma$ simultaneously. Hence, any such $\phi$ satisfies
\[
    s(a\circ\phi)(\gamma)=s\langle a,\phi(\gamma)\rangle=\langle as,\phi(\gamma)\rangle\ne0
    \qquad(\gamma\in\Gamma,\ 0\ne s\in\cO),
\]
since $as\ne0$ by torsion-freeness. Thus the equidistribution
property applies to $a\circ\phi\in R^\vee$.

Using the common marginals once more, we obtain
\[
    a_*\nu
    =\int_H (a\circ\phi)_*p_T\,d\Lambda(\phi)
    \xrightarrow[T\to\infty]{w^*} m_{\T_{\cO}},
\]
by dominated convergence.
Hence $a_*\nu=m_{\T_{\cO}}$ for every $0\ne a\in X^\vee$.
In particular, $\widehat\nu(a)=0$
for all such $a$, so $\nu=m_X$.
\end{proof}

Taking $\cO=\Z$ gives Theorem~\ref{thm:intro-criterion} of the introduction.
Indeed, the existence of a totally irrational point forces $\hat X$ to be
torsion-free and hence, unless $X$ is trivial, $R$ to have characteristic zero.
In this case $\Z$-irrationality on $X$ is precisely total irrationality. Beware that in Theorem~\ref{thm:intro-criterion} we used multiplicative notation for characters whereas here we use additive notation and compose with the exponential $\theta\mapsto \mathrm{e}(\theta)$.

\subsection*{The coupling for general actions}

Let $\Gamma$ be a countable semigroup acting continuously on a compact
space $X$. Consider the map
\[
    \iota\colon X\longrightarrow X^\Gamma,\qquad
    \iota(x)(\gamma)=\gamma x.
\]
Define
\[
    \mathcal C_X:=\overline{\Gamma\cdot\iota(X)}
    =\overline{\big\{(g\gamma x)_{\gamma\in\Gamma}
        \mid g\in\Gamma,\ x\in X\big\}}\subset X^\Gamma.
\]
Here $\Gamma$ acts diagonally on $X^\Gamma$. Notice that $\mathcal C_X$
is also invariant under the shifts $(\sigma_h\phi)(\gamma)=\phi(\gamma h)$.

Let $\mu$ be a non-degenerate probability measure on $\Gamma$, and let $\nu$ be a $\mu$-stationary
probability measure on $X$. Then there exists a probability measure
$\Lambda$ on $\mathcal C_X$ such that
\[
    (\operatorname{ev}_\gamma)_*\Lambda=\nu
    \qquad\text{for every }\gamma\in\Gamma.
\]
As before, we may take any weak-$*$ accumulation point of
$\Lambda_n=\mu^{*n}*\iota_*\nu$, where the convolution is taken with
respect to the diagonal action. As the evaluation maps are equivariant, we have
\[
    (\operatorname{ev}_\gamma)_*\Lambda_n
    =\mu^{*n}*(\gamma_*\nu)\longrightarrow\nu.
\]

Any closed relation among the coordinates of the configurations $\iota(x)$, $x\in X$, which is
preserved by the diagonal action holds throughout $\mathcal C_X$.
More precisely, let $D\subseteq X^m$ be closed and $\Gamma$-invariant,
and suppose that $(\gamma_1x,\ldots,\gamma_mx)\in D$ for all $x\in X$.
Then
\[
    \big(\phi(\gamma_1),\ldots,\phi(\gamma_m)\big)\in D
    \qquad\text{for every }\phi\in\mathcal C_X.
\]

Finally, the fact that all the marginals of $\Lambda$ coincide allows
us to average over $\Gamma$ independently of $\mu$. Indeed, for every
probability measure $p$ on $\Gamma$ we have
\[
    \nu=\int_{\mathcal C_X}\phi_*p\,d\Lambda(\phi).
\]
Suppose, for instance, that $Y\subseteq X$ is a Borel set of full
$\nu$-measure. Since $\Gamma$ is countable, $\phi(\Gamma)\subseteq Y$
for $\Lambda$-almost every $\phi$. Thus, if for some sequence $(p_n)$
of such probability measures and some probability measure $m$ on $X$
we have
\[
    \phi_*p_n\longrightarrow m
    \qquad\text{for every }\phi\in\mathcal C_X
    \text{ with }\phi(\Gamma)\subseteq Y,
\]
then $\nu=m$ by dominated convergence.

\subsection*{One for all}

Equidistribution for one auxiliary random walk can provide the measures
$p_T$ in Criterion~\ref{thm:equidistribution-criterion}. Let $\Gamma$ be a
multiplicative set in $R$, acting on $R^\vee$ by
$(h\chi)(r)=\chi(rh)$.

\begin{criterion}[Equidistribution from one walk]\label{cor:one-for-all}
    Suppose that for some $\kappa\in\Prob{\Gamma}$ we have
    \[
        (\operatorname{ev}_{1_R})_*(\kappa^{*n}*\delta_\chi)
        \longrightarrow m_{\T_{\cO}}
    \]
    for every $\chi\in R^\vee$ taking only $\cO$-irrational values on $\Gamma$. Then $(R,\Gamma)$ is
    equidistributing. The same holds for convergence in Cesàro averages.
\end{criterion}

\begin{proof}
    Since $(h\chi)(1_R)=\chi(h)$, take $p_n=\kappa^{*n}$, or its Cesàro averages.
\end{proof}

\begin{remark}\label{rem:one-for-all-two-sided}
    If $\Gamma$ is a group of units of $R$, we may also use a walk on
    $\Gamma\times\Gamma$, acting by $((g,h)\chi)(r)=\chi(g^{-1}rh)$.
    Indeed, if $q(g,h)=g^{-1}h$ and $\beta_T\in\Prob{\Gamma\times\Gamma}$,
    then
    \[
        (\operatorname{ev}_{1_R})_*(\beta_T*\delta_\chi)=\chi_*(q_*\beta_T).
    \]
    Thus the same convergence assumption gives equidistribution with
    $p_T=q_*\beta_T$. In particular we may take $\beta_T=\kappa^{*T}$
    or its Cesàro averages for any auxiliary law $\kappa$ on $\Gamma\times\Gamma$.
\end{remark}

We can also use stationary measures of a single auxiliary walk.

\begin{prop}[One for all for stationary measures]\label{prop:one-for-all-stationary}
    Let $\mathcal C_X$ be the coupling space of a continuous action of a
    countable semigroup $\Gamma$ on a compact space $X$. Fix any
    $\kappa\in\Prob{\Gamma}$. If $\nu$ is stationary for a non-degenerate
    $\mu\in\Prob{\Gamma}$, then there is a $\kappa$-stationary measure on
    $\mathcal C_X$, for the shift action, all of whose evaluation
    marginals are $\nu$.
\end{prop}

\begin{proof}
    The couplings with all marginals equal to $\nu$ form a nonempty compact
    convex set. The shifts preserve this set since they reindex the marginals.
    Starting with the coupling $\Lambda$, any weak-$*$ accumulation point
    of the Cesàro averages of $\kappa^{*n}*\Lambda$ is a
    $\kappa$-stationary measure in this set.
\end{proof}

\section{Equidistributing polynomials}\label{sec:weyl}
In this section we explore  concrete constructions of sequences of measures $p_T$ that satisfy Criterion~\ref{thm:equidistribution-criterion}. 

\subsection*{Weyl's equidistribution theorem}
Our starting point is  proving a generalized version of Weyl's equidistribution theorem that works over an arbitrary countably infinite integral domain $\cO$.

In  characteristic zero, the treatment of Meyerovitch \cite[Theorem~1.1]{Mey22} suffices for our needs.
Part of what makes the positive characteristic case more difficult is seen in the following example due to Carlitz~\cite[(6.8)]{Carlitz52}. Take $\cO=\F_p[x]$ and let
$\theta=\sum_{j=1}^\infty x^{-p^j}\in\T_{\cO}$. This point is
$\cO$-irrational because its coefficients are not eventually periodic.
Yet $\theta(u^p)=0$ for every $u\in\cO$. Indeed, as explained in Section~\ref{sec:framework}, $\theta(u^p)$ is obtained from the coefficient of $x^{-1}$ in $u^p\theta$, and this coefficient vanishes. Hence $\mathrm{e}(u^p\theta)=1$ for every $u$, so $u^p\theta$ does not equidistribute in $\T_{\cO}$ as we average over larger sets of $u$.
In \cite{BL16}, Bergelson and Leibman overcome this by allowing the equidistribution to occur in a proper subgroup that takes into account the Frobenius map. But they treat only the case of $\F_q[x]$.

Another way to overcome this, is by adding the assumption that the degree of the polynomial does not exceed the characteristic of $\cO$. As we shall see, this is not a severe restriction once multivariate polynomials are permitted. This allows for a formulation that is practical when $\cO$ is arbitrary. 
By a multivariate polynomial with coefficients in $\T_{\cO}$ we mean an expression of
the form
\[
    P(t)=\sum_\alpha t^\alpha\theta_\alpha,\qquad
    t=(t_1,\ldots,t_m)\in \cO^m,\quad \theta_\alpha\in\T_{\cO},
\]
where $\alpha$ runs over a finite subset of $\Z_{\geq 0}^m$,
$t^\alpha=t_1^{\alpha_1}\cdots t_m^{\alpha_m}$ and
$|\alpha|=\alpha_1+\cdots+\alpha_m$.
Thus for $s\in\cO$ we have
\[
    P(t)(s)=\sum_\alpha\theta_\alpha(st^\alpha).
\]
The degree of $P$ in $t_i$ is the largest exponent $\alpha_i$ among the monomials with $\theta_\alpha\ne 0$.

The proof of the classical equidistribution appears in many texts. We followed
\cite{Tao10,Tao14} when developing this extended theorem, and it may be useful for the reader to revisit the argument in the classical case first.

Recall that a F{\o}lner sequence in an abelian group $L$ is a sequence $(F_T)$ of nonempty finite subsets of $L$ such that
\[
    \frac{|(a+F_T)\triangle F_T|}{|F_T|}\longrightarrow 0
    \qquad\text{as }T\to\infty,\quad \text{for every }a\in L.
\]

\begin{thm}[Weyl equidistribution]\label{thm:weyl}
    Let $P$ be as above. If $\cO$ has positive characteristic $p$,
    assume that  $P$ has degree less than $p$ in each of its variables.
    Suppose that $\theta_\alpha$ is $\cO$-irrational for some
    $\alpha$ with $|\alpha|\geq 1$. Then for any F{\o}lner
    sequence $(F_T)$ in $(\cO^m,+)$ we have
    \begin{equation}\label{eq:weyl-thm}
        \frac{1}{|F_T|}\sum_{t\in F_T}\delta_{P(t)}
        \xrightarrow[T\to\infty]{w^*}m_{\T_{\cO}}.
    \end{equation}
    The same holds for any F{\o}lner sequence in a finite-index
    (additive) subgroup $H$ of $\cO^m$ provided that either $[\cO^m:H]\ne0$ in $\cO$, or that $\theta_\alpha$ is $\cO$-irrational for some
    $\alpha$ with $|\alpha|\geq 2$.
\end{thm}

\begin{proof}
    Put $L=(\cO^m,+)$ and let $H$ be the finite-index subgroup of $L$
    in which $(F_T)$ is a F{\o}lner sequence, possibly $L$ itself.
    Let $\mathcal{P}_H$ be the class of polynomials satisfying the hypotheses of the theorem for this $H$.

    It suffices to show that for any $L$-invariant mean $\mathbf{m}$ on $L$, and any $P\in\mathcal{P}_H$, we have
    \begin{equation}\label{eq:weyl}
        \mathbf{m}(\mathrm{e}(P)1_H)=0.
    \end{equation}
    Indeed, assuming this has been shown, we may conclude as follows. Let $\eta_T\in \ell^1(L)\subset \ell^\infty (L)^*$ be the uniform probability measure on $F_T$, and let $\mathbf{m}'\in\ell^\infty(L)^*$ be any
    weak-$*$ accumulation point of $(\eta_T)$. Then $\mathbf{m}'$ is a mean on $L$, which is supported on $H$ (i.e. $\mathbf{m}'(f)=\mathbf{m}'(f1_H)$), and which is moreover  $H$-invariant because of the F{\o}lner property. Its average 
    \[
        \mathbf{m}:=\frac{1}{[L:H]}\sum_{a\in L/H}a.\mathbf{m}'
    \] 
    is therefore an $L$-invariant mean. Note that $(a.\mathbf{m}')(\mathrm{e}(P)1_H)=0$ for all $a\in L\backslash{H}$ because $\mathbf{m}'$ is supported on $H$.
    Thus, assuming (\ref{eq:weyl}),
    \[
        \mathbf{m}'(\mathrm{e}(P))=[L:H] \mathbf{m}(\mathrm{e}(P)1_H)=0.
    \]
    Note that if $P\in\mathcal{P}_H$, then so is $sP$ for any $0\ne s\in\cO$. Thus, we in fact have 
    \[
        \mathbf{m}'(\mathrm{e}(sP))=0, \qquad (0\ne s\in\cO).
    \]
    By the way $\mathbf{m}'$ was constructed, this shows that 
    \[
        \frac{1}{|F_T|}\sum_{t\in F_T}\mathrm{e}(sP(t))\xrightarrow[T\to\infty]{}0,\qquad (0\ne s\in\cO).
    \]
    This gives convergence
    to zero of every nontrivial Fourier coefficient, which implies the convergence  (\ref{eq:weyl-thm}).

    We now prove \eqref{eq:weyl}. Let $\mathbf{m}$ be an $L$-invariant mean on $L$. Define the
    positive semi-definite inner product on $\ell^\infty(L)$ by
    \[
        \langle f_1,f_2\rangle_{\mathbf{m}}=\mathbf{m}(f_1\overline f_2).
    \]
    We proceed simultaneously for all finite-index subgroups $H$ of $L$ by induction on the maximal degree $r$
    of a monomial with $\cO$-irrational coefficient. Choose $\alpha$
    with $|\alpha|=r$ and $\theta_\alpha$ $\cO$-irrational, and fix $i$
    with $\alpha_i>0$. Write $e_i$ for the $i$-th standard basis vector of $L$.
    Choose an element $0\ne b\in\cO$ that annihilates all coefficients of degree
    greater than $r$. The corresponding terms remain invariant under  translations by $he_i$ with $h\in b\cO$. In other words, if we split the polynomial $P$ as a sum  $P=P_{\leq r}+P_{>r}$ according to the degree of each monomial, we have that $P_{>r}(t+he_i)=P_{>r}(t)$, as can easily be verified for each monomial by the binomial formula.

    Assume first that $r=1$, so $P_{\leq r}$ is linear. In this case, $P\in\mathcal{P}_H$ implies that $q=[L:H]$ is non-zero in $\cO$. 
    Since $\theta_\alpha$ is $\cO$-irrational, $bq\theta_\alpha\ne 0$, and so we may choose $h\in bq\cO$ with
    $\theta_\alpha(h)\ne 0$. We have
    \[
        P(t+he_i)=P_{\leq 1}(t+he_i)+P_{>1}(t+he_i)=P(t)+h\theta_\alpha,
    \]
    and therefore
    \[
        \mathrm{e}(P(t+he_i))=e^{2\pi i\theta_\alpha(h)}\mathrm{e}(P(t)).
    \]
     In addition, since $he_i\in qL\subseteq H$, $1_H$ is invariant under the translation $t\mapsto t+he_i$. Hence, as $\mathbf{m}$ is $L$-invariant we have
    \[
        \langle \mathrm{e}(P),1_H\rangle_{\mathbf{m}}
        =e^{2\pi i\theta_\alpha(h)}\langle \mathrm{e}(P),1_H\rangle_{\mathbf{m}}.
    \]
    This proves
    \eqref{eq:weyl} since $e^{2\pi i\theta_\alpha(h)}\ne 1$.

    Suppose now $r\geq 2$. For $h\in b\cO$ put $P_h(t)=P(t+he_i)$.
    We claim that the unit vectors $\mathrm{e}(P_h)$, regarded as elements of the inner product space $(\ell^\infty(L),\langle\cdot,\cdot \rangle_{\mathbf{m}})$, are pairwise orthogonal.
    Indeed, for $h\ne k$ the polynomial $P_h-P_k$ has degree $r-1$
    and its coefficient at $t^{\alpha-e_i}$ is
    $\alpha_i(h-k)\theta_\alpha$. This coefficient is $\cO$-irrational,
    since the degree assumption ensures that $\alpha_i\ne 0$ in $\cO$.
    Thus $P_h-P_k\in\mathcal{P}_L$, so the induction hypothesis gives
    \[
        \langle \mathrm{e}(P_h),\mathrm{e}(P_k)\rangle_{\mathbf{m}}
        =\langle \mathrm{e}(P_h-P_k),1_L\rangle_{\mathbf{m}}=\mathbf{m}(\mathrm{e}(P_h-P_k))=0.
    \]
    Since $H$ has finite index, there are infinitely many $h\in b\cO$
    with $he_i\in H$. For each such $h$, translation invariance gives
    \[
        \langle \mathrm{e}(P_h),1_H\rangle_{\mathbf{m}}=\langle \mathrm{e}(P),1_H\rangle_{\mathbf{m}}.
    \]
    Bessel's inequality applied to $1_H$ and any $n$ of these
    orthonormal vectors gives
    \[
        n\big|\langle \mathrm{e}(P),1_H\rangle_{\mathbf{m}}\big|^2
        \leq \langle 1_H,1_H\rangle_{\mathbf{m}}\leq 1.
    \]
    Letting $n\to\infty$ now gives \eqref{eq:weyl}.
\end{proof}

\subsection*{Equidistributing polynomial families}
We will now give a criterion for equidistribution of polynomial families, and 
then apply it to special linear groups.
\begin{criterion}[Polynomial equidistribution]\label{prop:polynomial-equidistribution}
    Let $R$ be a unital $\cO$-algebra and $\Gamma$ a multiplicative
    set in $R$. Suppose that there exists a multivariate polynomial $g_t=\sum_\alpha t^\alpha f_\alpha$, with $f_\alpha\in R$, satisfying
    \begin{enumerate}
        \item $g_t\in \Gamma$ for all $t$ in a finite index subgroup $H<\cO^m$.
        \item\label{item:coefficient-span} the $\cO$-span of the coefficients $f_\alpha$ with $|\alpha|\geq 2$
    contains $b\gamma$ for some $0\ne b\in\cO$ and $\gamma\in\Gamma$.
    \item If the characteristic of $\cO$ is $p>0$, then the degree of
    $g_t$ in each variable is less than $p$. 
    \end{enumerate}
    Then $(R,\Gamma)$ is equidistributing.
    
    Moreover,  in (\ref{item:coefficient-span}), one can take $|\alpha|\geq 1$,  provided that $[\cO^m:H]\ne 0$ in $\cO$ (e.g. if $H=\cO^m$).
\end{criterion}

\begin{proof}
    Take any F{\o}lner sequence $(F_T)$ in $H$ and set
    \[
        p_T=\frac{1}{|F_T|}\sum_{t\in F_T}\delta_{g_t}.
    \]
    Let $\chi\in R^\vee$ be such that $\chi(\gamma')$ is $\cO$-irrational
    for every $\gamma'\in\Gamma$. Then $\chi(b\gamma)=b\chi(\gamma)$
    is $\cO$-irrational. Since the $\cO$-torsion points of $\T_{\cO}$
    form an $\cO$-submodule, at least one of the coefficients spanning
    $b\gamma$ has $\cO$-irrational image under $\chi$. Theorem~\ref{thm:weyl} applied to the polynomial
    \[
        P(t)=\chi(g_t)=\sum_\alpha t^\alpha\chi(f_\alpha)
    \]
    gives $\chi_*p_T\xrightarrow[T\to\infty]{w^*}m_{\T_{\cO}}$, as desired.
\end{proof}

We return to the setting of Theorem~\ref{Thm:SLn}.

\begin{prop}\label{prop:SL-equidistribution}
    Let $\cO$ be a countably infinite integral domain, $d\geq 2$
    and $\Gamma$ a multiplicative set in $R=\mathrm{Mat}_d(\cO)$ containing
    a finite-index subgroup $\Delta$ of $\SL{d}{\cO}$.
    Then the pair $(R,\Gamma)$ is equidistributing.
\end{prop}

\begin{proof}
    Define the following $2d$-variable polynomial
    \begin{equation}\label{eq:cyclic-family}
        g_{t,s}=\prod_{i=1}^d
        (1+t_iE_{i,i+1})(1+s_iE_{i+1,i}),
        \qquad (t,s)\in\cO^{2d},
    \end{equation}
    where the indices of $E_{i,j}$ are taken mod $d$.
    For each $i\ne j$, the map $u\mapsto 1+uE_{i,j}$ is a group
    homomorphism from $(\cO,+)$ into $\SL{d}{\cO}$. Let $H$ be the
    intersection of the preimages of $\Delta$ under these maps. Then
    $H$ has finite index in $\cO$, and $g_{t,s}\in\Gamma$ for $(t,s)\in H^{2d}$.

    The coefficient of $t_i s_i$ is $E_{i,i+1}E_{i+1,i}=E_{i,i}$.
    Thus the quadratic coefficients span $1_R=\sum_i E_{i,i}$.
    Since $g_{t,s}$ has degree one in each variable, the assertion follows
    from Criterion~\ref{prop:polynomial-equidistribution}.
\end{proof}

\begin{Cor}\label{cor:SL-haar-uniqueness}
    Let $\cO,d$ and $\Gamma$ be as above. Then the action of
    $\Gamma$ on $\T_\cO^d$ is Haar-stiff.
\end{Cor}

\begin{proof}
    Apply the equidistribution criterion for stiffness (Criterion~\ref{thm:equidistribution-criterion})
    to the right $\mathrm{Mat}_d(\cO)$-module of row vectors
    $\cO^d$. It is torsion-free over $\cO$, so in particular
    the Haar measure on its dual is $\cO$-irrational.
\end{proof}

\subsection*{Polynomial families in characteristic zero}

We conclude with an application to subgroups which may be of
infinite index. It relies on the existence of unipotents. The next
section gives an auxiliary-walk argument that does not require them.

\begin{prop}\label{prop:unipotent-equidistribution}
    Let $\Gamma<\SL{d}{\Z}$ act irreducibly on $\Q^d$.
    If $\Gamma$ contains a non-trivial unipotent element, then
    $(\mathrm{Mat}_d(\Z),\Gamma)$ is equidistributing.
\end{prop}

\begin{proof}
    Fix  a non-trivial unipotent $u\in\Gamma$. Then
    \[
        u^{t_0}=\sum_{r=0}^{d-1}\binom{t_0}{r}(u-1)^r
    \]
    is a polynomial in $t_0\in\Z$ with  coefficients  in $\mathrm{Mat}_d(\Q)$. By replacing $u$ with its power $u^{d!}$, and using that $(u-1)^k=0$ for $k\geq d$, we may assume that the coefficients all lie in $\mathrm{Mat}_d(\Z)$.
    
    Let $I$ be the $\Q$-span of all nonempty products of matrices of the
    form $\gamma u\gamma^{-1}-1$, with $\gamma\in\Gamma$. Then $I$ is a
    nonzero ideal of the algebra $S=\Q 1+I$, and $\Gamma$ normalizes $S$.
    The Jacobson radical $J$ of $S$ is therefore normalized by $\Gamma$.
    Since $J$ is nilpotent, $J\Q^d$ is a proper $\Gamma$-invariant subspace.
    By irreducibility it is zero, so $J=0$.

    Since $S$ is finite-dimensional and $J=0$, it is semisimple.
    By the Artin--Wedderburn theorem, $I$ is a product of simple factors
    of $S$ and has an identity $e$. Conjugation by $\Gamma$ preserves
    $I$, so it fixes $e$. Thus the image $e\Q^d$ of the matrix $e$ is a
    nonzero $\Gamma$-invariant subspace. By irreducibility it is all of
    $\Q^d$, and since $e^2=e$, we have $e=1$. In particular, $1\in I$, so $1$ is a rational linear combination of
nonempty products of matrices of the form $v-1$, where $v$ is a conjugate of $u$ in $\Gamma$. Fix such a linear combination for $1$. Reading it from left to right,
list the conjugates $v_1,\ldots,v_m$, giving each occurrence of a conjugate
its own variable. The polynomial
$g_t=v_1^{t_1}\cdots v_m^{t_m}$ has integral coefficients and takes
values in $\Gamma$ for every $t\in\Z^m$.

Consider one product $(w_1-1)\cdots(w_k-1)$ in the expression for $1$.
Set all variables belonging to the other products equal to zero.
Writing $s_1,\ldots,s_k$ for the remaining variables, this leaves
$w_1^{s_1}\cdots w_k^{s_k}$. Since $w_i^{s_i}$ has constant term $1$,
the terms involving every $s_i$ are exactly the terms of
\[
    (w_1^{s_1}-1)\cdots(w_k^{s_k}-1).
\]
Evaluating at $s_1=\cdots=s_k=1$ shows that $(w_1-1)\cdots(w_k-1)$ is
the sum of the coefficients of these terms. Thus $1$ lies in the
rational span of the nonconstant coefficients of $g_t$. Clearing
denominators puts a nonzero integer multiple of $1$ in their
integer span, and the polynomial criterion applies.
\end{proof}

In particular, the action of $\Gamma$ on $\T^d$ is Haar-stiff by
Criterion~\ref{thm:equidistribution-criterion}.

\section{Equidistribution from random walks}\label{sec:one-for-all}

We apply Remark~\ref{rem:one-for-all-two-sided} to random walks on tori.

\begin{Cor}\label{cor:torus-stiffness}
    Let $d\geq 2$ and let $\Gamma<\GL{d}{\Z}$. Suppose that $\Gamma$
    acts strongly irreducibly on $\R^d$, or that it acts strongly
    irreducibly on $\Q^d$ and the identity component of its Zariski
    closure is semisimple without compact factors. Then the pair $(R,\Gamma)$ is equidistributing, where $R=\mathrm{Mat}_d(\Z)$.
\end{Cor}

\begin{proof}
    Let $\bG$ be the Zariski closure
    of $\Gamma$ and set $\Delta=\Gamma\cap\bG^\circ$. Then $\Delta$ has
    finite index in $\Gamma$ and is Zariski dense in $\bG^\circ$. Put $R=\mathrm{Mat}_d(\Z)$.  We first give the proof under the stronger assumption that $\Gamma$
    acts strongly irreducibly on $\C^d$. This demonstrates the idea while avoiding  a few technicalities.

    The action of $\Delta\times\Delta$ on
    $\mathrm{Mat}_d(\C)$ given by $(g,h)r=grh^{-1}$ is irreducible, being
    the external tensor product of the irreducible representation of
    $\Delta$ on $\C^d$ and its dual. Thus, the corresponding representation on the Lie algebra of the torus
    $R^\vee=\mathrm{Mat}_d(\T)$ is irreducible.
    Its Zariski closure is connected, being the image of
    $\bG^\circ\times\bG^\circ$, and the acting matrices have determinant one.
    Choose $\kappa$ of full support on $\Delta\times\Delta$ with a finite
    exponential moment. If $\chi\in R^\vee$ is such that $\chi(1_R)\in \T$ is irrational
    then clearly $\chi$ is a non-torsion point of $R^\vee$. Hence by He and de Saxc\'e
    \cite[Theorem~1.1]{HdS22} we have
    \[
        \kappa^{*n}*\delta_\chi\longrightarrow m_{R^\vee}.
    \]
    Evaluation at $1_R$ sends Haar measure to Haar measure, so
    Remark~\ref{rem:one-for-all-two-sided} applies.

    Suppose now that $\Gamma$ acts strongly irreducibly on $K^d$, where
    $K=\R$ or $\Q$. The action of $\Delta\times \Delta$ on $\mathrm{Mat}_d(K)$ need no longer be
    irreducible. Observe, however, that it is irreducible on the smaller algebra $E=\operatorname{span}_K\Delta$. Indeed, a submodule is a two-sided ideal of $E$. But by the Artin--Wedderburn theorem, $E$ is simple, as it admits a faithful simple module, namely the module $K^d$. In fact, the action is strongly irreducible, since every
    finite-index subgroup of $\Delta\times\Delta$ has the same Zariski closure.

    Put $B=\operatorname{span}_{\Z}\Delta$, so that $B\otimes_{\Z}K=E$.
    By Lemma~\ref{lem:equidistribution-heredity},
    it suffices to show that $(B,\Delta)$ is equidistributing. For $K=\R$
    we simply repeat the above argument with $B$ in place of $R$.
    For $K=\Q$ we use instead \cite[Corollary~1.6]{HdS25}, since the
    Zariski closure of the action on $B^\vee$, being an algebraic image
    of $\bG^\circ\times\bG^\circ$, is again semisimple without compact factors.
\end{proof}

\begin{remark}\label{rem:group-generation}
    We now explain how a slight modification of the above proof settles Furstenberg's stiffness problem in its original formulation; Namely, for $\Gamma=\SL{d}{\Z}$ acting on $\T^d$, it suffices that the support of $\mu$ generate $\Gamma$ as a group. Indeed, replace  $\mu$ by $(\mu+\delta_1)/2$, and put $S=\Gamma_\mu$. Choose a finite set $F\subset S$ containing $1$ and generating $\Gamma$ as a group. In the above proof take $\kappa$ uniform on $F^{-1}\times F$. Its support generates $\Gamma\times\Gamma$ as a group, so the Zariski closure is unchanged, since the Zariski closure of a matrix semigroup in $\mathrm{GL}$ is a group \cite[Lemma~5.15]{BQ16}. But now $g^{-1}h\in S$ for every $(g,h)$ in the support of $\kappa^{*n}$. Thus Remark~\ref{rem:one-for-all-two-sided} gives equidistribution for $(\mathrm{Mat}_d(\Z),S)$, and Criterion~\ref{thm:equidistribution-criterion} applies to $S$. The argument for rational points in Section~\ref{sec:elementary} goes through verbatim. 
\end{remark}

\section{Rational points}\label{sec:rational-points}

To complete the proofs of Theorem~\ref{Thm:SLn} and Corollary~\ref{cor:intro-zariski} we need to deal with
the $\cO$-rational points. Strong
irreducibility is crucial here. What follows is simply an extension of
Lemma~\ref{lem:rational-torus} to the general setting.

\subsection*{Rational points and torsion points}

Let $\cO$ be a countably infinite integral domain with fraction
field $K$, let $A$ be a \emph{finitely generated} $\cO$-module that is torsion-free over $\cO$. Set
\[
    X=A^\vee,\qquad V=A\otimes_{\cO} K.
\]
We regard $A$ as an $\cO$-submodule of $V$. Let $\Gamma$ be a countable
group acting on the right on $A$ by $\cO$-module automorphisms,
and hence on the left on $X$ by $\langle a,gx\rangle=\langle ag,x\rangle$. Denote by
$X_{\mathrm{tor}}$ the set of $\cO$-torsion points of $X$.

\begin{prop}\label{prop:rational-points}
    Suppose that $\Gamma$ acts strongly irreducibly on $V$.
    Let $\mu\in\Prob{\Gamma}$ be non-degenerate and let
    $\nu\in\Prob{X}$ be $\mu$-stationary and ergodic.
    Then either $\nu$-a.e. point is $\cO$-irrational, or $\nu$-a.e. point is $\cO$-torsion. 
\end{prop}

\begin{proof}
    For $x\in X$, let $\Ann_A(x)$ be the $\cO$-submodule of elements
    $a\in A$ with $\langle a,x\rangle=0$. Set
    \[
        V_x=\Ann_A(x)\otimes_{\cO}K\subseteq V.
    \]
    We have $V_x=\{0\}$ if and only if $x$ is $\cO$-irrational, by definition of $\cO$-irrationality. We also have
    $V_x=V$ if and only if $x\in X_{\mathrm{tor}}$.
    Indeed, if $V_x=V$, then for each of the finitely many generators
    of $A$ some nonzero multiple belongs to $\Ann_A(x)$. Taking a common
    multiple gives $0\ne r\in\cO$ with $Ar\subseteq\Ann_A(x)$, which
    means that $rx=0$. The converse is immediate.

    The Grassmannian $\mathrm{Gr}(V)$ of all $K$-linear subspaces of $V$
    is countable. The map $x\mapsto V_x$ is Borel and $\Gamma$-equivariant,
    with $V_{gx}=V_xg^{-1}$. Thus, the pushforward of $\nu$ is an ergodic
    $\mu$-stationary measure on a countable space and such, it is uniform on a
    finite orbit by Proposition~\ref{prop:countable-stiff}. The stabilizer of any $V_0$ in this orbit has finite index in $\Gamma$.
    By strong irreducibility, $V_0$ is either $\{0\}$ or $V$, and so
    $V_x=V_0$ almost surely. The statement of the proposition thus follows. 
\end{proof}

It is only at this point that we make the further assumption that every nonzero ideal of $\cO$ is of finite index. Equivalently,  $\cO/r\cO$ is finite for every $0\ne r\in \cO$. In
this case
\[
    X[r]:=\{x\in X:rx=0\}=\Ann_X(Ar)\cong(A/Ar)^\vee
\]
is finite. Indeed $A$ is finitely generated over $\cO$, and so $A/Ar$ is finitely generated over the finite ring
$\cO/r\cO$. Thus
$X_{\mathrm{tor}}=\bigcup_{0\ne r\in \cO}X[r]$ is countable
and each of its points has finite orbit.

By Proposition~\ref{prop:countable-stiff}, an ergodic $\mu$-stationary
probability measure giving full measure to $X_{\mathrm{tor}}$ is uniform
on a finite $\Gamma$-orbit.

\subsection*{The special linear group}

Let us now complete the proofs of two results stated in the introduction. 

\begin{proof}[Proof of Theorem~\ref{Thm:SLn}]
    Set $A=\cO^d$ and let $K$ be the fraction field of $\cO$. Every
    finite-index subgroup of $\Gamma$ contains a nontrivial $1+tE_{i,j}$
    for each $i\ne j$, since the elementary subgroups are infinite.
    Its invariant $K$-subspaces of $K^d$ are therefore invariant under
    all $E_{i,j}$, which generate $M_d(K)$. Thus $\Gamma$ acts strongly
    irreducibly. By ergodic decomposition it suffices to treat ergodic
    $\nu$. For the first assertion, the condition $\nu(X[r])=0$ for all
    $0\ne r\in\cO$ is equivalent to $\nu(X_{\mathrm{tor}})=0$ and therefore
    holds on almost every ergodic component.

    If $\nu(X_{\mathrm{tor}})=0$, then $\nu$ gives full measure to the
    $\cO$-irrational points by Proposition~\ref{prop:rational-points},
    so it is Haar by Corollary~\ref{cor:SL-haar-uniqueness}. This proves
    the first assertion. Under the additional finite-index assumption,
    the other case is $\nu(X_{\mathrm{tor}})=1$, where $\nu$ is uniform
    on a finite $\Gamma$-orbit as observed above. Both types of ergodic
    measures are $\Gamma$-invariant, so the action is stiff.
\end{proof}

\begin{proof}[Proof of Corollary~\ref{cor:intro-zariski}]
    Let $\nu$ be a $\mu$-stationary probability for a non-degenerate
    $\mu\in\Prob{\Gamma}$. By ergodic decomposition it suffices to
    consider ergodic $\nu$. Since the dual action on $\Q^d$ is strongly
    irreducible, Proposition~\ref{prop:rational-points} applies with
    $A=\Z^d$. If $\nu$ gives full measure to the torsion points, it is
    uniform on a finite $\Gamma$-orbit in $\Q^d/\Z^d$. Otherwise $\nu$
    gives full measure to the totally irrational points. By
    Corollary~\ref{cor:torus-stiffness}, $(\mathrm{Mat}_d(\Z),\Gamma)$
    is equidistributing, so $\nu$ is Haar by
    Criterion~\ref{thm:equidistribution-criterion}. Thus every stationary
    measure is a countable convex combination of Haar measure and uniform measures
    on finite $\Gamma$-orbits in $\Q^d/\Z^d$, and hence is $\Gamma$-invariant.
\end{proof}

We also include the following result, which gives stiffness without any assumption on the Zariski closure of $\Gamma$. This seems to be new also for finitely supported measures. 
\begin{thm}\label{thm:unipotent-stiffness}
    Let $\Gamma<\SL{d}{\Z}$ act irreducibly on $\Q^d$ and suppose that
    $\Gamma$ contains a non-trivial unipotent element. Then the action
    of $\Gamma$ on $\T^d$ is stiff.
\end{thm}

\begin{proof}
Let $\nu$ be ergodic and $\mu$-stationary.
For $x\in\T^d$, consider the closed subgroup $\overline{\langle x \rangle}$ that it generates, and take $C_x$ to be the connected component containing $x$. Thus $C_x$ is a rational translate of a subtorus, and is the minimal among those that contain  $x$. The map $x\mapsto C_x$
is Borel, equivariant and takes only countably many values. By
Proposition~\ref{prop:countable-stiff} its law is uniform on a finite
$\Gamma$-orbit. Choose a finite-index subgroup $\Delta$ preserving each
of these translates and  fixing a chosen torsion point in each.
The hitting measure $\mu'$ on $\Delta$ is non-degenerate and $\nu$ is
stationary for it (see e.g. \cite[Proposition~2.20]{bader2022charmenability}).
Fix one such translate, written as  $C=z+T$, with $z$ rational, and note that the conditional measure
$\nu_C=\nu(\,\cdot\mid C_x=C)$ is $\mu'$-stationary. As $\Delta$ fixes $z$,
translating $\nu_C$ by $-z$ gives a stationary measure on $T$, which is totally irrational (as a measure on $T$) by minimality of $C_x$.

Choose $N\geq 1$ such that $v_i^N\in\Delta$ for all the factors in the
polynomial $g_t$ of Proposition~\ref{prop:unipotent-equidistribution}.
Then the polynomial $g_{Nt}$ takes values in $\Delta$, and the $\Q$-span of its nonconstant coefficients
still includes $1$. By polynomial interpolation, each
coefficient $f$ of $g_{Nt}$ is a rational linear combination of the values of $g_{Nt}$.
Clearing denominators, we see that $nf$ preserves $T$ for some $n\geq 1$.
Since the group $T$ is divisible, $f(T)=f(nT)=nf(T)\subseteq T$. The
nonconstant coefficients restrict to endomorphisms of $T$ and still span
the identity on $T$ over $\Q$. Thus Criteria~\ref{prop:polynomial-equidistribution}
and~\ref{thm:equidistribution-criterion} give Haar measure on $T$.
It follows that $\nu$ is the uniform average of the Haar measures on
these translates and hence is $\Gamma$-invariant.
\end{proof}

\section{Actions on nilmanifolds}\label{sec:nilmanifolds}

Let $N$ be a connected, simply connected, nilpotent Lie group with a lattice $\Lambda<N$. Let  $\Gamma$ be a group acting by  automorphisms of $N$ while preserving $\Lambda$.
Write $X=N/\Lambda$, $\mathfrak n=\operatorname{Lie}(N)$ and let $G$ be the
Zariski closure of $\Gamma$ in $\mathrm{GL}(\mathfrak n)$. As in
Theorem~\ref{thm:nilmanifolds}, we assume that $G^\circ$ is semisimple without
compact factors. 
The approach we towards showing that the action of  $\Gamma$ on $X$ is stiff, is via the one-for-all scheme, using known stiffness results of Benoist and Quint and applying them to the coupling space. In many cases, e.g. in the presence of unipotents, an independent proof can be employed as well, as done for the toral case in Section \ref{sec:weyl}. 

We start by  noting that the coupling space is finite-dimensional, and in fact contained in a nilmanifold.  Recall from Section~\ref{sec:framework} that the coupling space is
\[
    \mathcal C_X=\overline{\{(sgx)_{g\in\Gamma}:s\in\Gamma,\ x\in X\}}
    \subseteq X^\Gamma,\qquad (\sigma_h\phi)(g)=\phi(gh).
\]
Here we view $\phi\in X^\Gamma$ as a map $\Gamma\to X$ and write
$\mathrm{ev}_g(\phi)=\phi(g)$.

\begin{lem}\label{lem:nil-coupling}
    There is a compact nilmanifold $Y=U/D\subseteq X^\Gamma$ containing
    $\mathcal C_X$. Each evaluation $\mathrm{ev}_g:Y\to X$ is induced by a
    Lie group homomorphism $e_g:U\to N$ sending $D$ into $\Lambda$.
    The shifts act by automorphisms on $Y$ and their action on
    $\operatorname{Lie}(U)$ extends algebraically to $G$.
\end{lem}

\begin{proof}
    For each $s\in\Gamma$ consider the homomorphism
    \[
        \iota_s:N\longrightarrow N^\Gamma,\qquad \iota_s(n)(g)=sgn.
    \]
    Its differential is $F_s(v)(g)=sgv$, for $v\in\mathfrak n$. Consider the (infinite-dimensional) product Lie algebra $\mathfrak n^\Gamma$, and let $\mathfrak u$ be the Lie subalgebra
    generated by the $F_s(\mathfrak n)$.
    Since $F_s$ depends linearly on the matrix
    $s\in\operatorname{End}_{\R}(\mathfrak n)$, the sum of these spaces is
    finite dimensional. So is $\mathfrak u$, since brackets of length greater
    than the nilpotency class of $N$ vanish.

    For $h\in\Gamma$ we have
    \begin{equation}\label{eq:nil-shift}
        \sigma_h F_s(v)=F_s(hv),
    \end{equation}
    so the shifts preserve $\mathfrak u$.
    Choose a basis of $\mathfrak u$ from among the $F_s(v)$ and all their
    iterated Lie brackets. By
    (\eqref{eq:nil-shift}) and the bilinearity of the bracket, the entries of the matrix
    of $\sigma_h$ in this basis are polynomials in the entries of $h$.
    These polynomials thus define $\sigma_h$ for all $h\in G$.
    The identities $\sigma_{hk}=\sigma_h\sigma_k$ and
    $\sigma_h[f,f']=[\sigma_h f,\sigma_h f']$ continue to hold by Zariski density.

    Set $U=\exp(\mathfrak u)\leq N^\Gamma$ and $D=U\cap\Lambda^\Gamma$. It is easy to see that $D$ is discrete. 
    For $s\in\Gamma$ and $\lambda\in\Lambda$ we have
    \[
        \exp F_s(\log\lambda)
        =(sg\lambda)_{g\in\Gamma}\in D.
    \]
    Since $\log\Lambda$ spans $\mathfrak n$, the logarithms of these
    elements generate $\mathfrak u$ as a Lie algebra. Hence any connected Lie subgroup of $U$ containing $D$ has Lie algebra $\mathfrak u$ and so equals $U$. By Mal'cev's theorem \cite[Theorem~2.1]{Rag72}, $D$ is cocompact in $U$, so that $Y=U/D$ is a nilmanifold.    The map $uD\mapsto (u(g)\Lambda)_{g\in\Gamma}$ is injective by the
    definition of $D$. Its image contains each
    $(sgx)_{g\in\Gamma}$ by construction, hence also $\mathcal C_X$.
\end{proof}

Write $\pi_X:X\to T_X=N/([N,N]\Lambda)$ for the maximal torus factor of $X$.
Let $\pi_Y:Y\to T_Y=U/([U,U]D)$ be the maximal torus factor of $Y$.
Since $e_1$ sends $[U,U]$ into $[N,N]$, evaluation at $1$ induces a
homomorphism $\overline{\mathrm{ev}}_1:T_Y\to T_X$ making the following
diagram commute.
\[
    \begin{tikzcd}[column sep=5.5em,row sep=2.3em]
        Y=U/D \arrow[r,"\mathrm{ev}_1"] \arrow[d,"\pi_Y"']
            & X=N/\Lambda \arrow[d,"\pi_X"] \\
        T_Y \arrow[r,"\overline{\mathrm{ev}}_1"'] & T_X
    \end{tikzcd}
\]
In the other direction, for each $s\in\Gamma$ we have
$\iota_s(\Lambda)\subseteq D$, so $\iota_s$ induces a homomorphism
$j_s:T_X\to T_Y$. These maps are $\Gamma$-equivariant, since
$\sigma_h\iota_s(n)=\iota_s(hn)$ gives $\sigma_hj_s(x)=j_s(hx)$.
Moreover, since the $F_s(\mathfrak n)$ generate $\mathfrak u$ as a Lie
algebra, their images span its abelianization. In other words,
\begin{equation}\label{eq:nil-span}
    \operatorname{Lie}(T_Y)=\sum_{s\in\Gamma}dj_s\big(\operatorname{Lie}(T_X)\big).
\end{equation}

We now prove Haar-stiffness under  additional assumptions.

\begin{prop}\label{prop:nil-haar}
    Suppose that $G$ is Zariski connected and $T_X$ has no nonzero
    $\Gamma$-invariant character. Let $\mu\in\Prob{\Gamma}$ be non-degenerate
    and let $\nu$ be a $\mu$-stationary probability measure on $X$.
    If $(\pi_X)_*\nu$ is totally irrational, then $\nu=m_X$.
\end{prop}

\begin{proof}
    Choose a finitely generated Zariski dense subgroup $\Gamma_0\leq\Gamma$ (one may take $\Gamma_0=\Gamma$ if $\Gamma$ is finitely generated). Let $\kappa$ be a finitely supported probability measure on $\Gamma_0$ whose support
    generates $\Gamma_0$. By Proposition~\ref{prop:one-for-all-stationary}
    there is a $\kappa$-stationary coupling $\rho$ on $\mathcal C_X\subseteq Y$
    for the shift action, with all marginals equal to $\nu$. In particular,
    writing $\bar\rho=(\pi_Y)_*\rho$, we have
    \[
        (\mathrm{ev}_1)_*\rho=\nu
        \qquad\text{and}\qquad
        (\overline{\mathrm{ev}}_1)_*\bar\rho=(\pi_X)_*\nu.
    \]

    By Lemma~\ref{lem:nil-coupling}, the Zariski closure of the shifts by
    $\Gamma_0$ on $\mathfrak u$ is an algebraic image of $G$. It is therefore
    Zariski connected and semisimple without compact factors. By Benoist and
    Quint \cite[Corollary~1.3]{BQ13II}, almost every $\kappa$-ergodic
    component of $\rho$ is $\Gamma_0$-invariant and is a finite average of
    Haar probabilities on connected affine subnilmanifolds permuted by
    $\Gamma_0$.

    We deduce from $(\mathrm{ev}_1)_*\rho=\nu$ that $\pi_X(\phi(1))$ is totally
    irrational for $\rho$-almost every $\phi$. Thus for almost every ergodic
    component of $\rho$ and each of its finitely many affine pieces $Z$, this holds for
    Haar-almost every $\phi\in Z$. Fix such a piece $Z$ and choose
    $\phi\in Z$ with $\pi_X(\phi(1))$ totally irrational. We will show that
    $\mathrm{ev}_{1*}m_Z=m_X$.

   To that end, consider the bottom row of the diagram. Put $y=\pi_Y(\phi)$
    and write $\pi_Y(Z)=y+B$ for a subtorus $B\leq T_Y$. Then
    $\overline{\mathrm{ev}}_1(y)=\pi_X(\phi(1))$ is totally irrational.
    Let $\Delta$ be the stabilizer of $Z$ in $\Gamma_0$. It has finite
    index and is therefore Zariski dense in $G$ by connectedness.
    Since $\Delta$ preserves $y+B$, it preserves $B$ and fixes the point
    $y+B$ in $T_Y/B$.

    We claim that every $\Delta$-fixed point of $T_Y/B$ is torsion.
    Indeed, $\operatorname{Lie}(T_X)$ has no nonzero $\Delta$-invariant
    linear form. Such a form would be $\Gamma$-invariant by Zariski density,
    and since the fixed space in the dual is defined over $\Q$, there would
    also be a nonzero invariant character of $T_X$. By \eqref{eq:nil-span},
    $\operatorname{Lie}(T_Y/B)$ is a quotient of a finite direct sum of
    copies of $\operatorname{Lie}(T_X)$ as a $\Delta$-module. By complete
    reducibility it has no nonzero fixed vector. Thus the fixed point
    group of $\Delta$ in $T_Y/B$ has zero Lie algebra and is finite.

    In particular, $my\in B$ for some $m\geq1$. Hence
    $\overline{\mathrm{ev}}_1(B)$ contains $m\overline{\mathrm{ev}}_1(y)$,
    which is still totally irrational. It follows that
    \[
        \pi_X\big(\mathrm{ev}_1(Z)\big)=\overline{\mathrm{ev}}_1(y+B)=T_X.
    \]

    Finally, write $Z=L\phi$ for a connected subgroup $L\leq U$.
    Then $\mathrm{ev}_1$ pushes Haar on $Z$ to Haar on $e_1(L)\phi(1)$.
    Putting $\mathfrak h=\operatorname{Lie}(e_1(L))$, surjectivity onto
    $T_X$ gives $\mathfrak n=\mathfrak h+[\mathfrak n,\mathfrak n]$.
    Writing $(\mathfrak n_j)$ for the lower central series, we have
    \[
        \mathfrak n=\mathfrak h+\mathfrak n_j
        \quad\Longrightarrow\quad
        [\mathfrak n,\mathfrak n]=[\mathfrak h+\mathfrak n_j,\mathfrak h+\mathfrak n_j]
        \subseteq\mathfrak h+\mathfrak n_{j+1}.
    \]
    Thus $\mathfrak n=\mathfrak h+\mathfrak n_j$ for every $j$, so
    $\mathfrak h=\mathfrak n$ by nilpotency. Hence $\mathrm{ev}_1(Z)=X$
    and $\nu=(\mathrm{ev}_1)_*\rho=m_X$.
\end{proof}

\subsection*{Proof of stiffness}

Identify $T_X$ with $\R^d/\Z^d$ and write $P:N\to\R^d$ for the
abelianization map, so that $P(\Lambda)=\Z^d$. We first take care of rational points. 

\begin{lem}\label{lem:nil-rational-characters}
    Suppose $G$ is Zariski connected and $T_X$ has no nonzero
    $\Gamma$-invariant character. Let $\nu$ be an ergodic stationary
    probability measure on $X$ for a non-degenerate walk on $\Gamma$.
    Then either $\nu=m_X$ or there is a $\Gamma$-equivariant surjective
    homomorphism $p:N\to\R^r$, for some $r\geq1$ and some linear action
    of $\Gamma$ on $\R^r$, such that $p(\Lambda)$ is a lattice and the
    image of $\nu$ in $\R^r/p(\Lambda)$ is supported on a finite orbit of
    torsion points.
\end{lem}

\begin{proof}
    Put $\eta=(\pi_X)_*\nu$ and $A=T_X^\vee=\Z^d$. As in the proof of
    Proposition~\ref{prop:rational-points}, for $x\in T_X$ set
    \[
        V_x=\Ann_A(x)\otimes_{\Z}\Q\subseteq\Q^d.
    \]
    The map $x\mapsto V_x$ is Borel and equivariant and takes values in
    a countable space. By Proposition~\ref{prop:countable-stiff}, and
    ergodicity, its law is supported on a single finite orbit. The
    stabilizer of any $V$ in this orbit has finite index in $\Gamma$ and
    is therefore Zariski dense in $G$. Thus $G$ preserves the real span
    of $V$, and $\Gamma$ preserves its intersection with $\Q^d$, which
    is $V$. Hence $V_x=V$ for $\eta$-almost every $x$.

    If $V=0$, then $\eta$ is totally irrational, so $\nu=m_X$ by
    Proposition~\ref{prop:nil-haar}.
    Now suppose  that $V\ne0$. Choose a $\Q$-basis $v_1,\ldots,v_r$ of $V$ in
    $\Z^d$ and put
    \[
        p:N\longrightarrow\R^r,\qquad
        p(n)=\big(v_1\cdot P(n),\ldots,v_r\cdot P(n)\big).
    \]
    This is a surjective homomorphism. Since $V$ is $\Gamma$-invariant,
    so is $H=\ker p$, and we equip $\R^r=N/H$ with the induced action.
    The group $p(\Lambda)$ has finite index in $\Z^r$ since the $v_i$ are
    linearly independent. For $\nu$-almost every $n\Lambda$ we have
    $V_{\pi_X(n\Lambda)}=V$, so some nonzero integer multiple of each
    $v_i$ belongs to $\Ann_A(\pi_X(n\Lambda))$. Thus $v_i\cdot P(n)\in\Q$
    for all $i$. It follows that the image of $\nu$ in $\R^r/p(\Lambda)$
    is supported on torsion points, hence on a single finite orbit by
    ergodicity and Proposition~\ref{prop:countable-stiff}.
\end{proof}

\begin{proof}[Proof of Theorem~\ref{thm:nilmanifolds}]
    By \cite[Lemma~2.21]{bader2022charmenability}, it suffices to prove
    stiffness for the finite-index normal subgroup $\Gamma\cap G^\circ$, so we might as well assume that $G$ is Zariski connected. The proof is by induction on $\dim N$. Let $\mu\in\Prob{\Gamma}$ be non-degenerate.
    By ergodic decomposition it suffices to prove invariance of every
    ergodic $\mu$-stationary probability measure $\nu$ on $X$.

    Consider first the case where $T_X$ has a nonzero invariant character. Choose a
    primitive one, that is one which is not a proper power, and lift it to a $\Gamma$-invariant Lie group homomorphism $p:N\to\R$ with $p(\Lambda)=\Z$.
    By ergodicity, the induced map $X\to\R/\Z$ is constant $\nu$-almost
    surely, say equal to $t+\Z$. By complete reducibility, $dp$ admits a
    $\Gamma$-equivariant linear section $s:\R\to\mathfrak n$. Thus
    $n_0=\exp(s(t))$ is fixed by $\Gamma$ and $p(n_0)=t$.

    Put $H=\ker p$. Translation by $n_0^{-1}$ identifies this fiber
    $\Gamma$-equivariantly with the fiber over $0$. Since $p(\Lambda)=\Z$, we have $p^{-1}(\Z)=H\Lambda$, so the latter fiber is
    \[
        H\Lambda/\Lambda\simeq H/(H\cap\Lambda).
    \]
    In particular, $H\cap\Lambda$ is a lattice in $H$ since the fibre is
    compact. Now $H=\exp(\ker dp)$ is simply connected and has smaller
    dimension than $N$. Moreover, $\ker dp$ is $G$-invariant by Zariski
    density, so the Zariski closure of the action on $\operatorname{Lie}(H)$
    is an algebraic image of $G$ and is again connected semisimple without
    compact factors. Thus the induction hypothesis applies to
    $H/(H\cap\Lambda)$ and gives invariance of $\nu$.

    We may now assume that $T_X$ has no nonzero invariant character.
    By Lemma~\ref{lem:nil-rational-characters}, either $\nu=m_X$, in which
    case we are done, or we have a quotient $p:N\to\R^r$ as in the lemma.
    Put $H=\ker p$. Choose $m\geq1$ killing the finite orbit in $\R^r/p(\Lambda)$, so that $mp(n)\in p(\Lambda)$
    for $\nu$-almost every $n\Lambda$.

    We reduce to the fibre over $0$ by passing to a finite-to-one factor
    of $X$. The group
    \[
        \Lambda_m=\langle u\in N:u^m\in\Lambda\rangle
    \]
    is a $\Gamma$-invariant lattice containing $\Lambda$ with finite index
    \cite[\S3]{Dere16}. Taking $m$-th roots gives
    $p(\Lambda_m)=\frac1m p(\Lambda)$. Hence the finite-to-one map
    $q:N/\Lambda\to N/\Lambda_m$ sends $\nu$ to a measure on the fibre
    \[
        \{n\Lambda_m:p(n)\in p(\Lambda_m)\}=H\Lambda_m/\Lambda_m
          \simeq H/(H\cap\Lambda_m).
    \]
    As in the first case, $H$ is simply connected of smaller dimension,
    $H\cap\Lambda_m$ is a lattice in $H$ and the Zariski closure of the
    action on $\operatorname{Lie}(H)$ is an algebraic image of $G$.
    By induction $q_*\nu$ is invariant. Relative stiffness for finite-to-one
    maps \cite[Proposition~2.14]{bader2022charmenability} now gives
    invariance of $\nu$.
\end{proof}

\section*{Appendix: On how this project came about}\label{sec:epilogue}
We began working together at UCSD in early 2025, looking for a problem that interested us both. Our first idea was to study Furstenberg's stiffness problem, which is the subject of this paper, but we were unable to make any meaningful progress. We then gave some thought to whether every stationary random subgroup of $\SL{d}{\Z}$, with $d\geq 3$, is invariant, but this attempt did not bear fruit either.

A third direction turned out to be successful and led to our work in preparation \cite{FVprep}. The initial questions revolved around $C^*$-simplicity, stationary states, and freeness on the Poisson boundary, following the work of Hartman and Kalantar \cite{HK23}. Similar questions were also explored by Cascioli, Gilabert Vio, and Silva, and their excellent paper \cite{CGS26} helped us make sense of  various  dynamical notions.

A  related objective of ours was to explain the mysterious parallels that keep showing up between stationary and topological dynamics. In doing so, we defined orbit-proximality as a bridge between the two.

\begin{defn}[\cite{FVprep}]\label{def:orbit-proximal}
    Let $\Gamma\actson X$ be a dynamical system. A point $x\in X$ is \emph{orbit-proximal} if there is
    a sequence $(g_n)$ in $\Gamma$ such that
    \[
        g_n h x\longrightarrow x\qquad\text{for every }h\in\Gamma.
    \]
\end{defn}
Among the $\mu$-stationary measures are the invariant ones. At the other extreme are the $\mu$-proximal ones (sometimes called $\mu$-boundary). We found that for a $\mu$-proximal measure, almost every point is orbit-proximal. Conversely, any orbit-proximal point gives rise to a non-degenerate $\mu$ and a $\mu$-proximal measure supported on the orbit closure of the point.  

Amusingly, this framework turned out to be very helpful for the two previous problems we had unsuccessfully tried  to solve. Indeed, we constructed a non-normal subgroup of $\SL{d}{\Z}$, $d\geq3$, that is orbit-proximal (as a point in the Chabauty space with the conjugation action). We derive that there exists a non-invariant stationary random subgroup for some  non-degenerate (symmetric, finite entropy) probability measure $\mu$. This is in contrast to  a Furstenberg measure $\mu$, where the action is known to be  $\mu$-stiff \cite{BH21,FG23}.

On the other hand,   the only orbit-proximal point in the action of $\SL{d}{\Z}$ on $\T^d$ is $0_{\T^d}$. Indeed, take a finite set of matrices $F\subset \SL{d}{\Z}$  that sum up to $0$. Then, any orbit-proximal point $x\in\T^d$, with $g_n\in\Gamma$ satisfying $g_nfx\to x$ for all $f\in\Gamma$, must be torsion,  because
\[
    |F|x=\lim_n\sum_{f\in F} g_n fx=0.
\]
It then easily follows that $x=0$. Thus, for every non-degenerate $\mu$, the only $\mu$-proximal measure on $\T^d$ is $\delta_0$. In other words, the toral action is not a model for  any Poisson boundary and any non-trivial factor of it.
This falls short of solving Furstenberg's stiffness problem, but the ease with which it followed from our framework was encouraging. 

In order to address arbitrary stationary measures (as opposed to proximal ones), we considered orbit proximal measures on $X$, that is, orbit-proximal points of the dynamical system $\Gamma\actson \Prob{X}$. The action
on $X$ is stiff if and only if every such measure is $\Gamma$-invariant. We further refined this to obtain a characterization of stiffness which is stated at the level of points in $X$.

Up until this point we had made little use of LLMs. At the end of October 2026, we gave ChatGPT 6-Astra the short proof above about proximal measures on the torus, and asked  if it can verify stiffness using our  general stiffness characterization.
After a short while (21 minutes), it produced a nine-page PDF with a proof about six pages long. We verified and worked through the note while interacting with the LLM. It became clear that the proof uses only the attraction property $\mu^{*n}*f_*\nu\to\nu$ from \eqref{eq:intro-row-convergence}. In retrospect, this property expresses orbit-proximality of $\nu \in \Prob{X}$ for the semigroup action of $\Prob{\Gamma}$ on $\Prob{X}$. Indeed, most of the results in this paper work for any measure $\nu$ on $X$ that is an orbit-proximal point in this particular sense. Once this was clear, it was possible to give a short  proof of stiffness for $\SL{d}{\Z}\actson\T^d$, similar to what we present in Section~\ref{sec:elementary}. 

At first,  we felt that the argument is obscure, at times even magical, and we sought to understand the underlying structure that allowed such an elementary argument to go through. This led us to develop the coupling space and the equidistribution criterion presented in Section~\ref{sec:framework}. The one-for-all argument at the end of that section then followed naturally. We believe that this framework captures the essence of our method for proving stiffness, and sheds light on the proof given in Section~\ref{sec:elementary}. This  part was mostly human.

We suspected that our methods should apply in broader settings, and we used AI to explore various directions. This led to the argument for groups containing a
non-trivial unipotent element in Proposition~\ref{prop:unipotent-equidistribution}, and to the extension to nilmanifolds in Section~\ref{sec:nilmanifolds}. These interactions also convinced us that constructing a polynomial as in Section 3 or Section 5 is not feasible for  arbitrary thin subgroups of $\SL{d}{\Z}$. This is why we ended up presenting a proof that relies on previous equidistribution results along  with the one-for-all argument. In some of
the examples we explored, stiffness depended on the choice of $\mu$. See `\nameref{sec:negative-results}' in the introduction.

While finalizing the paper, we used AI for
literature exploration, argument refinement, and proofreading. The manuscript in its entirety was written by us.

\bibliographystyle{alpha}
\bibliography{ProjectSelfless}

@book{BQ16,
  author = {Benoist, Yves and Quint, Jean-Fran{\c{c}}ois},
  title = {Random walks on reductive groups},
  series = {Ergebnisse der Mathematik und ihrer Grenzgebiete. 3. Folge},
  volume = {62},
  publisher = {Springer, Cham},
  year = {2016},
  doi = {10.1007/978-3-319-47721-3}
}

@incollection{Furs98,
  author    = {Furstenberg, Hillel},
  title     = {Stiffness of group actions},
  booktitle = {Lie Groups and Ergodic Theory (Mumbai, 1996)},
  series    = {Tata Institute of Fundamental Research Studies in Mathematics},
  volume    = {14},
  pages     = {105--117},
  publisher = {Narosa Publishing House},
  year      = {1998}
}

@article{BFLM11,
  author  = {Bourgain, Jean and Furman, Alex and Lindenstrauss, Elon and Mozes, Shahar},
  title   = {Stationary measures and equidistribution for orbits of nonabelian semigroups on the torus},
  journal = {Journal of the American Mathematical Society},
  volume  = {24},
  number  = {1},
  pages   = {231--280},
  year    = {2011},
  doi     = {10.1090/S0894-0347-2010-00674-1}
}

@article{BQ13II,
  author  = {Benoist, Yves and Quint, Jean-Fran{\c{c}}ois},
  title   = {Stationary measures and invariant subsets of homogeneous spaces ({II})},
  journal = {Journal of the American Mathematical Society},
  volume  = {26},
  number  = {3},
  pages   = {659--734},
  year    = {2013},
  doi     = {10.1090/S0894-0347-2013-00760-2}
}

@article{HdS22,
  author  = {He, Weikun and de Saxc{\'e}, Nicolas},
  title   = {Linear random walks on the torus},
  journal = {Duke Mathematical Journal},
  volume  = {171},
  pages   = {1061--1133},
  year    = {2022}
}

@article{HdS25,
  author  = {He, Weikun and de Saxc{\'e}, Nicolas},
  title   = {Semisimple random walks on the torus},
  journal = {Ergodic Theory and Dynamical Systems},
  volume  = {45},
  number  = {10},
  pages   = {3090--3147},
  year    = {2025},
  doi     = {10.1017/etds.2025.3}
}

@misc{FVprep,
  author = {Frisch, Joshua and Vigdorovich, Itamar},
  title  = {Bridging topological and stationary dynamics},
  note   = {In preparation}
}

@article{BH21,
  author  = {Boutonnet, R{\'e}mi and Houdayer, Cyril},
  title   = {Stationary characters on lattices of semisimple {Lie} groups},
  journal = {Publications Math{\'e}matiques de l'IH{\'E}S},
  volume  = {133},
  pages   = {1--46},
  year    = {2021},
  doi     = {10.1007/s10240-021-00122-8}
}

@article{HLL22,
  author  = {He, Weikun and Lakrec, Tsviqa and Lindenstrauss, Elon},
  title   = {Affine random walks on the torus},
  journal = {International Mathematics Research Notices},
  volume  = {2022},
  number  = {11},
  pages   = {8003--8037},
  year    = {2022},
  doi     = {10.1093/imrn/rnaa322}
}

@article{FHTVF19,
  author  = {Frisch, Joshua and Hartman, Yair and Tamuz, Omer and {Vahidi Ferdowsi}, Pooya},
  title   = {{Choquet--Deny} groups and the infinite conjugacy class property},
  journal = {Annals of Mathematics},
  volume  = {190},
  number  = {1},
  pages   = {307--320},
  year    = {2019},
  doi     = {10.4007/annals.2019.190.1.5}
}

@article{bader2022charmenability,
  author={Bader, Uri and Vigdorovich, Itamar},
  title={Charmenability and stiffness of arithmetic groups},
  journal={J. Eur. Math. Soc.},
  volume={28},
  number={8},
  pages={3581--3621},
  year={2026},
  doi={10.4171/JEMS/1535}
}

@article{Kesten1959,
  author={Kesten, Harry},
  title={Full {Banach} mean values on countable groups},
  journal={Math. Scand.},
  volume={7},
  pages={146--156},
  year={1959},
  doi={10.7146/math.scand.a-10568}
}

@book{bekka2014kazhdan,
  title={Kazhdan's Property {(T)}},
  author={Bekka, B. and de la Harpe, P. and Valette, A.},
  isbn={9780511395116},
  series={New Mathematical Monographs},
  url={https://books.google.co.il/books?id=lFEtswEACAAJ},
  year={2014},
  publisher={Cambridge University Press}
}

@article{GR,
  title={Almost solutions of equations in permutations},
  author={Glebsky, L. and Rivera, L. M.},
  journal={Taiwanese Journal of Mathematics},
  volume={13},
  number={2A},
  pages={493--500},
  year={2009},
  publisher={The Mathematical Society of the Republic of China}
}

@article{Dere16,
    author = {Der{\'e}, Jonas},
    title = {Periodic and eventually periodic points of affine infra-nilmanifold endomorphisms},
    journal = {Discrete Contin. Dyn. Syst.},
    volume = {36},
    number = {10},
    pages = {5347--5368},
    year = {2016},
    doi = {10.3934/dcds.2016035},
}

@misc{Tao14,
    author = {Tao, Terence},
    title = {\href{https://terrytao.wordpress.com/2014/06/05/when-is-correlation-transitive/}{When is correlation transitive?}},
    howpublished = {What's new, 5 June},
    year = {2014},
}

@misc{Tao10,
    author = {Tao, Terence},
    title = {\href{https://terrytao.wordpress.com/2010/03/28/254b-notes-1-equidistribution-of-polynomial-sequences-in-torii/}{{254B}, {N}otes 1: {E}quidistribution of polynomial sequences in tori}},
    howpublished = {What's new, 28 March},
    year = {2010},
}

@misc{Mey22,
    author = {Meyerovitch, Tom},
    title = {Well-distribution of polynomial maps on locally compact groups},
    howpublished = {\href{https://arxiv.org/abs/2210.01429}{arXiv:2210.01429}},
    year = {2022},
}

@article{BL16,
    author = {Bergelson, Vitaly and Leibman, Alexander},
    title = {A {Weyl}-type equidistribution theorem in finite characteristic},
    journal = {Adv. Math.},
    volume = {289},
    pages = {928--950},
    year = {2016},
    doi = {10.1016/j.aim.2015.11.027},
}

@article{HK23,
    author = {Hartman, Yair and Kalantar, Mehrdad},
    title = {Stationary {$C^*$}-dynamical systems},
    journal = {J. Eur. Math. Soc.},
    volume = {25},
    number = {5},
    pages = {1783--1821},
    year = {2023},
    doi = {10.4171/JEMS/1225},
}

@article{FG23,
    author = {Fr{\k{a}}czyk, Miko{\l}aj and Gelander, Tsachik},
    title = {Infinite volume and infinite injectivity radius},
    journal = {Ann. of Math. (2)},
    volume = {197},
    number = {1},
    pages = {389--421},
    year = {2023},
    doi = {10.4007/annals.2023.197.1.6},
}

@article{Carlitz52,
    author = {Carlitz, Leonard},
    title = {Diophantine approximation in fields of characteristic $p$},
    journal = {Trans. Amer. Math. Soc.},
    volume = {72},
    number = {2},
    pages = {187--208},
    year = {1952},
}

@misc{CGS26,
    author = {Cascioli, Anna and {Gilabert Vio}, Mart{\'i}n and Silva, Eduardo},
    title = {Stationary boundaries on the space of amenable subgroups and {$C^*$}-simplicity},
    year = {2026},
    eprint = {2603.28228},
    archivePrefix = {arXiv},
    primaryClass = {math.GR},
    note = {arXiv:2603.28228}
}

@article{DynMal61,
  author = {Dynkin, E. B. and Malyutov, M. B.},
  title = {Random walk on groups with a finite number of generators},
  journal = {Dokl. Akad. Nauk SSSR},
  year = {1961},
  volume = {137},
  number = {5},
  pages = {1042--1045}
}

@article{KV83,
  author = {Kaimanovich, Vadim A. and Vershik, Anatoly M.},
  title = {Random walks on discrete groups: boundary and entropy},
  journal = {Ann. Probab.},
  year = {1983},
  volume = {11},
  number = {3},
  pages = {457--490},
  doi = {10.1214/aop/1176993497}
}

@article{Ers04,
  author = {Erschler, Anna},
  title = {Liouville property for groups and manifolds},
  journal = {Invent. Math.},
  year = {2004},
  volume = {155},
  number = {1},
  pages = {55--80},
  doi = {10.1007/s00222-003-0314-7}
}

@article{Jaworski2004,
  author  = {Jaworski, Wojciech},
  title   = {Countable amenable identity excluding groups},
  journal = {Canadian Mathematical Bulletin},
  volume  = {47},
  number  = {2},
  pages   = {215--228},
  year    = {2004},
  doi     = {10.4153/CMB-2004-021-1}
}

@article{Rosenblatt1981,
  author  = {Rosenblatt, Joseph},
  title   = {Ergodic and mixing random walks on locally compact groups},
  journal = {Mathematische Annalen},
  volume  = {257},
  number  = {1},
  pages   = {31--42},
  year    = {1981},
  doi     = {10.1007/BF01450653}
}

@book{Rag72,
  author    = {Raghunathan, M. S.},
  title     = {Discrete Subgroups of {Lie} Groups},
  series    = {Ergebnisse der Mathematik und ihrer Grenzgebiete},
  volume    = {68},
  publisher = {Springer-Verlag},
  year      = {1972}
}

\vspace{0.5cm}

\noindent\textsc{Josh Frisch, Department of Mathematics, University of California San Diego, 9500 Gilman Drive, La Jolla, CA 92093, USA}\par
\noindent\textit{Email address:} \texttt{jfrisch@ucsd.edu}\par
\noindent\textit{Webpage:} \url{https://joshfrisch.com/}

\vspace{0.5cm}

\noindent\textsc{Itamar Vigdorovich, Mathematical Institute, University of Oxford, Andrew Wiles Building, Woodstock Road, Oxford OX2 6GG, United Kingdom}\par
\noindent\textit{Email address:} \texttt{itamar.vigdorovich@maths.ox.ac.uk}\par
\noindent\textit{Webpage:} \url{https://sites.google.com/view/itamarv}
\end{document}